\documentclass[11pt]{article}
\usepackage[T1]{fontenc}
\usepackage{lmodern}
\usepackage[margin=1.12in]{geometry}
\usepackage{amsmath,amssymb,amsthm,mathtools}
\usepackage[hidelinks]{hyperref}
\hypersetup{pdfauthor={Zihao Wang},pdftitle={Sullivan's multi-bubble isoperimetric conjecture and its spherical analogue},pdfkeywords={isoperimetric clusters, multi-bubbles, spherical partitions, Mobius transformations}}
\numberwithin{equation}{section}
\allowdisplaybreaks[1]
\newtheorem{theorem}{Theorem}[section]
\newtheorem{lemma}[theorem]{Lemma}
\newtheorem{proposition}[theorem]{Proposition}
\newtheorem*{sullivanconjecture}{Sullivan's conjecture and its spherical analogue}
\theoremstyle{definition}
\newtheorem{definition}{Definition}[section]

\newcommand{\R}{\mathbb R}
\newcommand{\Sn}{\mathbb S}
\newcommand{\Hy}{\mathbb H}
\newcommand{\HH}{\mathcal H}
\newcommand{\Id}{\mathrm{Id}}
\newcommand{\dd}{\,\mathrm d}
\DeclareMathOperator{\tr}{tr}
\DeclareMathOperator{\Per}{Per}
\DeclareMathOperator{\dist}{dist}
\DeclareMathOperator{\diver}{div}
\title{Sullivan's multi-bubble isoperimetric conjecture\\and its spherical analogue}
\author{Zihao Wang}
\date{}
\newcommand{\Step}[1]{\par\smallskip\noindent\textit{#1}\enskip\ignorespaces}
\begin{document}
\maketitle

\begin{abstract}
We prove Sullivan's multi-bubble isoperimetric conjecture and its
spherical analogue. For \(n\ge2\) and \(1\le k\le n+1\), standard
clusters minimize perimeter in \(\R^n\) for \(k\) prescribed positive
finite volumes and on \(\Sn^n\) for \(k+1\) prescribed positive volumes
summing to \(|\Sn^n|\). The minimizers are unique up to label-preserving
isometries and null sets. Concavity of the assignment value in the site
Gram matrix yields a sharp spherical first-moment inequality. The proof
then uses M\"obius orbit comparison and a volume-preserving flat limit.
\end{abstract}

\begingroup
\small
\makeatletter
\renewcommand*\l@section[2]{%
  \addvspace{.35em}%
  \@dottedtocline{1}{0em}{1.5em}{\bfseries #1}{\bfseries #2}}
\makeatother
\tableofcontents
\endgroup
\clearpage

\section{Introduction}\label{sec:intro}

The multi-bubble isoperimetric problem minimizes total interface
area at prescribed chamber volumes, counting each shared interface
once. Sullivan's Euclidean conjecture is the isoperimetric assertion
in \cite[Problem~2]{SullivanMorgan}. Its spherical analogue is
formulated in \cite[\S1]{MNplateau}\cite[Conjecture~3.2]{MilmanICM}.

We write \(q=k+1\) for the number of labels. In \(\R^n\), \(k\)
counts the enclosed chambers and the last label denotes the exterior.
On \(\Sn^n\) all \(q\) chamber volumes are prescribed. The largest
simplex count \(q=n+2\) is the critical case, when the centered sites
span \(\R^{n+1}\).

\subsection{The conjectures and the main theorem}\label{sec:mainstatement}

Throughout the main comparison \(n\ge2\) is the ambient dimension,
\(m=n-1\) is the interface dimension, and \(D=n+1\) is the dimension
of the Euclidean space containing \(\Sn^n\). Labels \(i,j\) range from
\(1\) to \(q\) unless specified otherwise.

For a metric space \(X\), \(\HH_X^a\) is the \(a\)-dimensional
Hausdorff measure with the usual Euclidean normalization.
Write \(\dist_X\) for the metric,
\(B_r^X(p)=\{x\in X:\dist_X(x,p)<r\}\), and
\(\dist_X(x,K)=\inf_{p\in K}\dist_X(x,p)\) for \(K\ne\varnothing\).
We suppress the ambient-space indices when determined by context. If \(\mu\) is a measure, \(\mu\lfloor A\) denotes
its restriction to \(A\), and \(F_\#\mu\) denotes its pushforward
under \(F\). Use \(\mathbf1_A\) for the indicator of \(A\),
\(A\triangle B\) for symmetric difference, and \(\overline A\)
for closure. For a function \(f\), \(Df\) is its differential
or its distributional derivative as appropriate. The notation
\(BV_{\mathrm{loc}}(X)\) means that \(f\) is locally integrable
and \(Df\) is a locally finite vector measure, with total
variation \(|Df|\). The space \(C_c^\infty\) consists of smooth
functions or fields with compact support.

We use \(\cdot\), \(\langle\, ,\,\rangle\), and \(|\,\cdot\,|\)
for the relevant inner product and norm. For a linear map \(A\),
\(A^T\) is its adjoint, \(\Id_F\) is the identity on a space \(F\),
and \(\tr\) is the trace. For a subspace \(F\), \(\operatorname{proj}_F\)
is orthogonal projection, and \(v^\perp\) is the subspace
orthogonal to a vector \(v\). Write
\(\sigma_a=\HH^a(\Sn^a)\) for integers \(a\ge0\) and
\(\omega_d=\HH^d_{\R^d}(B_1^{\R^d}(0))\) for integers \(d\ge1\).
We use \(\HH^0\) as counting measure, so \(\sigma_0=2\).

\begin{definition}[Labeled clusters]\label{def:cluster}
Let \(X\) be a connected Riemannian \(n\)-manifold without boundary and
let \(q\ge2\) be an integer. For measurable \(A\subset X\) put
\(|A|_X=\HH_X^n(A)\). A measurable \(q\)-partition of \(X\)
is a tuple \(\Omega=(\Omega_1,\ldots,\Omega_q)\) satisfying
\[
 |\Omega_i\cap\Omega_j|_X=0\quad(i\ne j),\qquad
 \left|X\setminus\bigcup_{i=1}^q\Omega_i\right|_X=0 .
\]
It is a finite-perimeter \(q\)-cluster if
\[
 \mathbf1_{\Omega_i}\in BV_{\mathrm{loc}}(X)\quad(1\le i\le q),\qquad
 \sum_{i=1}^q |D\mathbf1_{\Omega_i}|(X)<\infty .
\]
A measurable set \(A\subset X\) has locally finite perimeter if
\(\mathbf1_A\in BV_{\mathrm{loc}}(X)\). For such \(A\), let
\(x\in\operatorname{supp}|D\mathbf1_A|\) and take \(r>0\) small
enough for \(B_r^X(x)\) to lie in a chart with a local
orthonormal frame. In that frame set
\[
 \Per_X(A):=|D\mathbf1_A|(X)\in[0,\infty],\qquad
 M_A(x,r):=\frac{D\mathbf1_A(B_r^X(x))}{|D\mathbf1_A|(B_r^X(x))}.
\]
The reduced boundary \(\partial^*A\) consists of the points
\(x\in\operatorname{supp}|D\mathbf1_A|\) where \(\lim_{r\downarrow0}M_A(x,r)\)
exists and has norm \(1\). On \(\partial^* A\) put
\(\nu_A(x)=-\lim_{r\downarrow0}M_A(x,r)\). The De Giorgi formula is
\[
 D\mathbf1_A=-\nu_A\,\HH_X^{n-1}\!\lfloor\partial^*A.
\]
\(\mathcal C_q(X)\) denotes the class of finite-perimeter \(q\)-clusters.
For measurable labeled partitions, \(\Omega\simeq_X\Theta\) means
\(|\Omega_i\triangle g(\Theta_i)|_X=0\) for every \(i\) and some
isometry \(g:X\to X\).
\end{definition}

For a partition with locally finite-perimeter cells the total perimeter
\(P_X(\Omega)\) is defined in \([0,\infty]\) by
\begin{equation}\label{eq:perimeter}
 P_X(\Omega)=\frac12\sum_i\Per_X(\Omega_i)
   =\sum_{i<j}\HH_X^{n-1}(\Sigma_{ij}),\qquad
 \Sigma_{ij}=\partial^*\Omega_i\cap\partial^*\Omega_j .
\end{equation}
On \(\Sigma_{ij}\) write \(\nu_{ij}=\nu_{\Omega_i}=-\nu_{\Omega_j}\)
almost everywhere, with \(\Sigma_{ji}=\Sigma_{ij}\) and
\(\nu_{ji}=-\nu_{ij}\). Each unordered pair is counted once in \(P_X\).

\begin{definition}[Volumes and profiles]\label{def:profile}
For a measurable \(q\)-partition \(\Omega\) of \(X\in\{\Sn^n,\R^n\}\),
where \(\Sn^n=\{x\in\R^{n+1}:|x|=1\}\) has the round metric, set
\begin{align*}
 V_{\Sn^n}(\Omega)&=(|\Omega_i|_{\Sn^n})_{i=1}^q,\qquad
 &\mathcal W_{\Sn^n}&=\mathcal V_q
   :=\{v\in(0,\infty)^q:\textstyle\sum_i v_i=\sigma_n\},\\
 V_{\R^n}(\Omega)&=(|\Omega_i|_{\R^n})_{i=1}^{q-1},
 &\mathcal W_{\R^n}&=(0,\infty)^{q-1}.
\end{align*}
\[
 \mathcal C_X(w)=\{\Omega\in\mathcal C_q(X):V_X(\Omega)=w\},
 \qquad I_X(w)=\inf_{\Omega\in\mathcal C_X(w)}P_X(\Omega).
\]
Here \(w\in\mathcal W_X\), and \(I_X\) is the isoperimetric profile.
In \(\R^n\), label \(q\) is the exterior, of infinite volume for
\(V_{\R^n}(\Omega)\in\mathcal W_{\R^n}\). On the sphere use \(V=V_{\Sn^n}\)
and \(V_i\) for its \(i\)-th component.
\end{definition}

\begin{definition}[Standard clusters]\label{def:standard}
Assume \(2\le q\le n+2\) and put \(D=n+1\). Choose the vertices \(c_i^0\in\R^D\) of a centered regular
\((q-1)\)-simplex. Let \(S_{0,i}\) be the cell on which the
linear score \(x\mapsto c_i^0\cdot x\) is strictly smallest.
\[
 \sum_i c_i^0=0,\qquad |c_i^0-c_j^0|=1\quad(i\ne j),\qquad
 S_{0,i}=\{x\in\Sn^n:(c_i^0-c_j^0)\cdot x<0\ \forall j\ne i\}.
\]
Write \(S_0=(S_{0,i})_{i=1}^q\) and let \(C_0\) be the
\(q\times D\) matrix with rows \((c_i^0)^T\).
The excluded ties are null sets. The orthogonal symmetries of the
simplex permute the labels, so \(|S_{0,i}|_{\Sn^n}=\sigma_n/q\).
A standard spherical cluster is \((\varphi(S_{0,i}))_i\), where
\(\varphi\) is a Möbius transformation of \(\Sn^n\)
(Definition~\ref{def:lorentz}). For \(\zeta\in S_{0,q}\) set
\[
 \pi_\zeta:\Sn^n\setminus\{\zeta\}\to\zeta^\perp,\qquad
 \pi_\zeta(x)=\frac{x-(\zeta\cdot x)\zeta}{1-\zeta\cdot x}.
\]
A standard Euclidean cluster is \((A\pi_\zeta(S_{0,i}\setminus
\{\zeta\}))_i\), where \(A:\zeta^\perp\to\R^n\) is a similarity.
\end{definition}

\begin{sullivanconjecture}
Fix \(n\ge2\) and \(1\le k\le n+1\), and set \(q=k+1\).
\begin{enumerate}
\item \emph{Euclidean conjecture.}
For each \(u\in(0,\infty)^k\), a standard \(k\)-bubble minimizes
\(P_{\R^n}\) in \(\mathcal C_{\R^n}(u)\).
\item \emph{Spherical analogue.}
For each \(v\in\mathcal V_q\), a standard spherical \(q\)-cluster
minimizes \(P_{\Sn^n}\) in \(\mathcal C_{\Sn^n}(v)\).
\end{enumerate}
In each formulation the minimizers constitute a single equivalence
class under \(\simeq_X\), represented by the standard cluster.
\end{sullivanconjecture}

\begin{theorem}[Multi-bubble theorem]\label{thm:main}
Let \(n\ge2\) and \(2\le q\le n+2\). For each
\(X\in\{\Sn^n,\R^n\}\) and every \(w\in\mathcal W_X\), there is a
standard cluster \(S_X(w)\in\mathcal C_X(w)\) such that
\[
 I_X(w)=P_X(S_X(w)),\qquad
 P_X(\Omega)=I_X(w)\ \Longleftrightarrow\
          \Omega\simeq_X S_X(w)
          \qquad(\Omega\in\mathcal C_X(w)).
\]
\end{theorem}

\subsection{Previous results}\label{sec:prior}

Almgren developed existence and almost-everywhere regularity for
constrained minimizers \cite{Almgren}. Taylor identified the
junctions in dimension three \cite{Taylor}, and Morgan treated
clusters on surfaces \cite{MorganSoap}. For generalized clusters
in homogeneous metric measure spaces, see \cite{NPST}. Milman
and Neeman proved boundary connectedness on simply connected
homogeneous manifolds with at most one end
\cite[Theorem~1.1]{MNboundary}.

Foisy, Alfaro, Brock, Hodges and Zimba proved the planar double-bubble
theorem \cite{Foisy}, and Masters treated \(\Sn^2\) \cite{Masters}.
In \(\R^3\), Hutchings's component estimates \cite{Hutchings}
and the equal-volume theorem of Hass and Schlafly \cite{HassSchlafly}
preceded the arbitrary-volume result of Hutchings, Morgan,
Ritor\'e and Ros \cite{HMRR}. The extension to higher dimensions
is due to Reichardt, Heilmann, Lai and Spielman \cite{RHLS} and
Reichardt \cite{Reichardt}. Lawlor treated constant pairwise surface tensions satisfying
the strict triangle inequalities \cite{LawlorWeighted}. For planar triple bubbles,
Cox and coauthors treated connected chambers and exterior
\cite{CoxTriple}, Wichiramala proved the general case \cite{Wichiramala},
and Lawlor gave a second planar proof and a proof on \(\Sn^2\)
\cite{Lawlor}. Thus the critical count \(q=4\) in dimension two
was settled in both spaces.

Montesinos Amilibia's account gives Brakke's existence theorem
and the uniqueness of standard Euclidean clusters within the
model family \cite[Theorems~2.1 and~4.2]{Montesinos}.
For isoperimetric \(q\)-clusters in \(\R^n\) and \(\Sn^n\) with
\(2\le q\le n+1\), Milman and Neeman proved reflection symmetry and
perpendicular spherical Voronoi structure. In a spherical representation
the quasi-centers lie in the common hyperplane of reflection.
The nonempty open cells, including the Euclidean exterior, are connected
\cite[Definition~1.7 and Theorem~1.9]{MNstructure}. They proved optimality
and uniqueness for \(2\le q\le\min\{5,n+1\}\)
\cite[Theorem~1.13]{MNstructure}. For \(q=6,\ n\ge5\) their later
work gives spherical optimality and uniqueness and Euclidean
optimality \cite[Theorem~1.1 and Corollary~1.2]{MNplateau}.
Wang's preprint proves optimality and uniqueness for all
\(2\le q\le n+1\) in both spaces \cite[Theorems~1.1--1.2]{Wang}.

In Gaussian dimension \(d\), Schechtman obtained perimeter bounds
\cite{Schechtman}, and Milman and Neeman proved the simplicial
minimization and uniqueness theorem for \(2\le q\le d+1\)
\cite[Theorems~1.1--1.2]{MNgaussian}. Taking cones in Gaussian dimension
\(n+1\) gives the equal-volume spherical result, including
\(q=n+2\) \cite[\S1.1]{MNplateau}. Write \(\Hy^n\) for hyperbolic space of curvature \(-1\).
Milman and Xu proved volume-constrained second-variation stability
for the standard models in \(\R^n,\Sn^n,\Hy^n\) with \(n\ge3\) and
\(2\le k\le n+1\), where \(k=q-1\) \cite[\S1.1]{MilmanXu}.
Milman's survey lists the critical case \(q=n+2\) for \(n\ge3\)
\cite[\S9, Problem~1]{MilmanICM}. Theorem~\ref{thm:main}
covers this count at arbitrary admissible positive volumes
and identifies every minimizer in the two spaces.

For double bubbles, Cotton and Freeman treated \(\Hy^2\), the
equal-volume case in \(\Hy^3\), and equal enclosed volumes with
exterior volume at least \(10\%\) in \(\Sn^3\)
\cite[Theorems~2.7, 1.2 and~1.1]{CottonFreeman}.
Corneli and coauthors treated the case in which the smaller enclosed
volume is at least \(0.85\) times the larger one in \(\Hy^3\) and the
case in which each of the three cells occupies more than \(10\%\) of
\(\Sn^3\) \cite[Theorems~6.3--6.4 in the authors' version]{Corneli}. Wang's preprints treat
double bubbles in \(\Hy^n\) for \(n\ge3\) and triple bubbles in
\(\Hy^2\) at arbitrary prescribed positive volumes
\cite[Theorem~1.3]{Wang}\cite[Theorem~1.1]{WangHtwo}.
Beyond the simplex count, the equal-area quadruple bubble in
\(\R^2\) and the equal-area dodecahedral partition of \(\Sn^2\)
are examples of other minimizing geometries
\cite{PaoliniTam,PaoliniTor,HalesSphere}.

\subsection{Proof strategy}\label{sec:strategy}

The fixed-capacity assignment is a semi-discrete optimal transport
problem with cost \(c_i\cdot x\) from \(x\) to label \(i\) and target
masses \(v_i\) \cite[\S1]{KMT}. The covariance bound \eqref{eq:cov}
and the realization of circulations by rotations
(Lemma~\ref{lem:rotation}) give the Gram-matrix Hessian bound
\eqref{eq:gramhess}. The supporting hyperplane at the standard model
then gives the sharp first-moment inequality \eqref{eq:moment} and its
equality case.

On the Möbius parameter space that comparison gives
\((\Delta+m)J\le0\) for the perimeter deficit
(Proposition~\ref{prop:orbit}). The angular estimate
\eqref{eq:w-decay} and a regular positive radial solution give
spherical optimality. A second positive radial solution gives
the pointwise lower bound \eqref{eq:ray}, which forces a
stereographic lift of any Euclidean minimizer to be standard.

\subsection{Perimeter formulas and external results}\label{sec:foundations}

On a Riemannian manifold
\(\nabla\) denotes the gradient on functions and the Levi-Civita
connection on vector fields. The convention is \(\Delta=\diver\nabla\).
Transposes of differentials use the metrics of their domain and
target. A subscript on \(D\) or \(\nabla\) indicates the variable
or space in which a derivative is taken. We identify a symmetric
bilinear form with its self-adjoint operator through the inner product.
A dot denotes a derivative
at the base parameter of the indicated variation, and a prime
denotes an ordinary one-variable derivative. We write \(s_+=\max\{s,0\}\).
Positive constants denoted by \(C_n,c_n\) depend only on \(n\) and
may change from line to line. A subscript on \(O\) specifies
the permitted dependence of its bound. For symmetric label operators
\(G\ge0\) and \(G>0\) mean positive semidefinite and positive definite,
respectively. Little-\(o\) and \(\sim\)
refer to the stated limit, with \(\sim\) denoting a ratio tending to one.

We use the De Giorgi structure theorem and Gauss--Green formula
in their local form \cite[\S\S15.1--15.2]{Maggi}. For a locally finite-perimeter
set \(A\), its reduced boundary is countably \((n-1)\)-rectifiable,
the measure representation in Definition~\ref{def:cluster} holds,
and the blow-up at a reduced-boundary point is the oriented tangent
half-space in local coordinates. In particular, for a smooth
compactly supported field \(Y\),
\[
 \int_A\diver_X Y\,\dd\HH_X^n
    =\int_{\partial^* A}Y\cdot\nu_A\,\dd\HH_X^{n-1}.
\]

At an intersection of two reduced boundaries, the disjoint
tangent half-spaces have opposite normals. No third reduced boundary
can meet there. Restrict the first identity of vector measures below to
the part of \(\partial^*\Omega_i\) belonging to no other reduced boundary.
Only \(D\mathbf1_{\Omega_i}=-\nu_{\Omega_i}\HH_X^{n-1}\lfloor\partial^*\Omega_i\)
contributes there. Its total variation gives the second identity.
\[
 \sum_{i=1}^q D\mathbf1_{\Omega_i}=0,\qquad
 \HH_X^{n-1}\!\left(\partial^*\Omega_i\setminus
             \bigcup_{j\ne i}\Sigma_{ij}\right)=0 .
\]
Taking total variations then gives \eqref{eq:perimeter}. For
\(A=\bigcup_{i\in I}\Omega_i\), cancellation on pairs internal to \(I\)
gives
\begin{align*}
 D\mathbf1_A
   &=-\sum_{\substack{i\in I\\j\notin I}}\nu_{ij}\,\HH_X^{n-1}\!\lfloor\Sigma_{ij},\\
 \HH_X^{n-1}\!\left(\partial^*A\triangle
               \bigcup_{i\in I,\,j\notin I}\Sigma_{ij}\right)&=0 .
\end{align*}
These partition identities are also recorded in
\cite[Exercise~29.7, (29.8)]{Maggi} and
\cite[\S2.3, (2.3)--(2.5)]{MNstructure}.

Let \(F:X\to X'\) be a smooth diffeomorphism of Riemannian
\(n\)-manifolds, \(A\subset X\) measurable, and \(\Omega\) a partition
with locally finite-perimeter cells. Write \(F\Omega=(F(\Omega_i))_i\).
For an \(a\)-plane \(T\subset T_xX\), put
\(J_a(DF|_T)=\sqrt{\det((DF|_T)^T DF|_T)}\).
With \(T_x\Sigma_{ij}\) the approximate tangent plane, the volume
and area formulas give
\begin{equation}\label{eq:area-flow}
 |F(A)|_{X'}=\int_A J_nF\,\dd\HH_X^n,\qquad
 P_{X'}(F\Omega)=\sum_{i<j}\int_{\Sigma_{ij}}
                  J_{n-1}(DF|_{T_x\Sigma_{ij}})\,\dd\HH_X^{n-1}.
\end{equation}
The integrals can have value \(+\infty\). For the flow \(F_t\) of a
smooth compactly supported \(Y\) and an orthonormal basis
\((\tau_a)_{a=1}^{n-1}\) of \(T\), differentiation gives
\begin{align*}
 \left.\frac{\mathrm d}{\mathrm dt}\right|_{0}
  \langle DF_t\tau_a,DF_t\tau_b\rangle
   &=\langle\nabla_{\tau_a}Y,\tau_b\rangle+
      \langle\tau_a,\nabla_{\tau_b}Y\rangle,\\
 \left.\frac{\mathrm d}{\mathrm dt}\right|_{0}J_{n-1}(DF_t|_T)
   &=\sum_{a=1}^{n-1}\langle\nabla_{\tau_a}Y,\tau_a\rangle
    =\diver_T Y .
\end{align*}
The full trace gives \(\left.\frac{\mathrm d}{\mathrm dt}\right|_0J_nF_t
=\diver_X Y\). Local finite perimeter is preserved by \(F\). For compactly
supported variations the Jacobians can be differentiated under the
volume and area integrals on the support \cite[\S\S17.1--17.3]{Maggi}.

\paragraph{Existence and interface regularity.}
Let \((X,g)\) be a smooth, complete, connected Riemannian
\(n\)-manifold without boundary and \(W:X\to\R\) smooth
\cite[Definition~2.1]{MNstructure}. Write
\(\mu^a=e^{-W}\HH_X^a\) for the weighted \(a\)-dimensional measure and
\(\mu=\mu^n\). A weighted cluster is a measurable partition with
locally finite-perimeter cells and finite total weighted perimeter
\(P_\mu(\Omega)=\tfrac12\sum_i\mu^{n-1}(\partial^*\Omega_i)\).
A \(\mu\)-minimizer minimizes this total perimeter with every
cell's \(\mu\)-volume prescribed.

\emph{Existence and boundedness} \cite[Theorem~2.3]{MNstructure}.
If \(\mu(X)=1\), a minimizing \(q\)-cluster exists for every
\(v\in[0,\infty)^q\) with \(\sum_i v_i=1\).
If \(X\) is noncompact and its isometries preserving \(\mu\)
have a compact quotient, a minimizing \(q\)-cluster exists
for any \(q-1\) prescribed nonnegative finite volumes and one
infinite volume. In the latter case every minimizer has bounded
total boundary after choosing the cell representatives.

\emph{Interface regularity} \cite[Theorem~2.4(i)--(ii)]{MNstructure}.
For every \(\mu\)-minimizing cluster one can choose open representatives
\(\Omega_i\), without changing the reduced boundaries, such that
\[
 \partial\Omega_i=\overline{\partial^*\Omega_i},\qquad
 \mu^{n-1}(\partial\Omega_i\setminus\partial^*\Omega_i)=0 .
\]
With \(\Sigma=\bigcup_i\partial\Omega_i\), each \(\Sigma_{ij}\) is
relatively open in \(\Sigma\) and is a locally finite union of smooth
embedded \((n-1)\)-manifolds. At every \(x\in\Sigma_{ij}\) there is an open
ball in which \(\Sigma_{ij}\) is a smooth embedded hypersurface and
all \(\Omega_k\) with \(k\notin\{i,j\}\) are absent.

On \(\Sn^n\) we use \(e^{-W}=\sigma_n^{-1}\) and prescribe the
normalized volumes \(v_i/\sigma_n\). Both perimeter and volume
are multiplied by the same constant. On \(\R^n\) we use \(W=0\).
The translations have a one-point quotient.
For a Euclidean minimizer take the open representatives above and
choose \(R>0\) such that the total boundary is contained in
\(B_R^{\R^n}(0)\). Outside the closed ball the disjoint open
cells cover the complement, since a point outside all open cells
and their boundaries would have a neighborhood of positive volume
missing every label. The complement of this ball is connected
for \(n\ge2\), so it belongs to a single cell. That cell must be
the exterior, and the other chambers are bounded.

\section{Fixed-capacity assignments and planar interfaces}\label{sec:capacity}

\begin{definition}[Sites and first moments]\label{def:sites}
Let \(q\ge2\).
Let \(\mathbf1=(1,\ldots,1)^T\in\R^q\) and let \(e_i\) be the
\(i\)-th coordinate vector of \(\R^q\). The centered label space \(E\)
and its orthogonal projection \(\Pi_E\) are
\[
 E=\mathbf1^\perp\subset\R^q,\qquad
 \Pi_E=\Id_{\R^q}-\tfrac1q\mathbf1\mathbf1^T,\qquad e_{ij}=e_i-e_j .
\]
A centered site matrix \(C:\R^D\to E\) has rows \(c_i^T\)
with \(c_i\in\R^D\) and \(\sum_i c_i=0\).
We use the matrix transpose on \(\R^q\), so \(C^T\mathbf1=0\).
Full rank means \(\operatorname{rank}C=q-1\), or equivalently that
the sites \(c_i\) are affinely independent. For vectors or
rows indexed by labels write \(a_{ij}=a_i-a_j\). For a measurable
partition \(\Omega\) of \(\Sn^n\) use the scaled first moments
\begin{equation*}
 N_i(\Omega)=-n\int_{\Omega_i}x\,\dd\HH^n(x),\qquad
 \sum_i N_i(\Omega)=-n\int_{\Sn^n}x\,\dd\HH^n(x)=0 .
\end{equation*}
The first-moment matrix \(N(\Omega)\) has row \(N_i(\Omega)^T\) at \(i\),
so \(N(\Omega):\R^D\to E\). For \(v\in\mathcal V_q\) the
fixed-capacity functional is
\begin{equation}\label{eq:h}
 h_v(C)=\sup_{V(\Omega)=v}\tr(C^TN(\Omega)).
\end{equation}
The supremum is over measurable \(q\)-partitions. Inverses of label
operators are taken on \(E\). When such an operator is used on
\(\R^q\), extend it by zero on \(\operatorname{span}\{\mathbf1\}\).
Traces are taken on the space on which the product acts.
\end{definition}

\begin{definition}[Scores and weighted adjacency]\label{def:scores}
For a full-rank \(C\) and a bias \(\beta\in E\) let
\begin{align*}
 s_i(x)&=c_i\cdot x+\beta_i,\qquad
 \Omega_i(C,\beta)=\{x\in\Sn^n:s_i(x)<s_j(x)\ \forall j\ne i\},\\
 \ell_{ij}&=|c_{ij}|,\qquad r_{ij}=(\ell_{ij}^2-\beta_{ij}^2)^{1/2}
 \quad (|\beta_{ij}|<\ell_{ij}).
\end{align*}
Write \(\Omega(C,\beta)=(\Omega_i(C,\beta))_{i=1}^q\),
and abbreviate \(V(\Omega(C,\beta))\) and its components
as \(V(C,\beta)\) and \(V_i(C,\beta)\).
For \(v\in\mathcal V_q\), a capacity partition at \(v\) is a
score partition with \(V(C,\beta)=v\).
The adjacency graph of a finite-perimeter cluster has vertex set
\(\{1,\ldots,q\}\) and an edge \(ij\) when
\(\HH_X^{n-1}(\Sigma_{ij})>0\). For symmetric weights \(w_{ij}\ge0\), put \(w=(w_{ij})_{i<j}\).
For \(z\in\R^q\), the weighted graph Laplacian and its quadratic form are
\[
 L[w]=\sum_{i<j}w_{ij}e_{ij}e_{ij}^T,\qquad
 z^TL[w]z=\sum_{i<j}w_{ij}(z_i-z_j)^2 .
\]
\end{definition}

The adjacency graph of a cluster with all cells of positive measure
in a connected \(X\) is connected. If \(I\) is a component with
\(\varnothing\ne I\subsetneq\{1,\ldots,q\}\), the partition formula for
the set \(A=\bigcup_{i\in I}\Omega_i\) gives
\[
 \Per_X(A)=\sum_{i\in I,\ j\notin I}\HH_X^{n-1}(\Sigma_{ij})=0 .
\]
A \(BV_{\rm loc}\) function with zero distributional derivative on a
connected manifold is almost everywhere constant. Locally the
statement follows by convolution of the distributional derivative in
charts, and the local constants agree on overlaps. Applying this to
\(\mathbf1_A\) contradicts \(|A|_X>0\) and \(|X\setminus A|_X>0\).
In particular \(L[w]|_E>0\) if the edges with \(w_{ij}>0\) form a connected graph.
\subsection{Capacity parameters and differentiability}

\begin{lemma}[Fixed-capacity assignment]\label{lem:capacity}
Fix \(v\in\mathcal V_q\). For every full-rank \(C:\R^D\to E\) there
is a unique \(\beta(C)\in E\) such that \(V(\Omega(C,\beta(C)))=v\).
The partition \(\Omega(C,\beta(C))\) is the unique maximizer in
\eqref{eq:h} up to null sets. On the full-rank locus
\(\beta\) is \(C^1\) and \(h_v\) is \(C^2\).

Write \(N=N(\Omega(C,\beta(C)))\) and take \(\Sigma_{ij}\)
from this capacity partition. For \(B:\R^D\to E\) with rows
\(a_i^T\), write
\(\eta=D\beta(C)[B]\) and \(\phi_{ij}(x)=a_{ij}\cdot x+\eta_{ij}\).
Then \(r_{ij}>0\) for all pairs, and, on the capacity partition,
\begin{align}
 \sum_{j\ne i}\int_{\Sigma_{ij}}\frac{\phi_{ij}}{r_{ij}}\,\dd\HH^m
   &=0 &&(1\le i\le q), \label{eq:zero-flow}\\
 Dh_v(C)[B]&=\tr(N^TB), \label{eq:dh}\\
 D^2h_v(C)[B,B]&=n\sum_{i<j}\int_{\Sigma_{ij}}
                       \frac{\phi_{ij}^2}{r_{ij}}\,\dd\HH^m .
 \label{eq:ddh}
\end{align}
\end{lemma}

\begin{proof}
\Step{Existence and optimality.}
Define the convex function \(\Phi_C:E\to\R\) by
\[
 \Phi_C(\beta)=\beta\cdot v-\int_{\Sn^n}\min_i
                    (c_i\cdot x+\beta_i)\,\dd\HH^n.
\]
Set \(b_*=\min_i\beta_i\), \(v_*=\min_i v_i>0\), and \(c_*=\max_i|c_i|\).
The index with \(\beta_i=b_*\) gives \(\min_i s_i(x)\le b_*+c_*\). Hence
\begin{align*}
 \Phi_C(\beta)&\ge\sum_i v_i(\beta_i-b_*)-\sigma_n c_*\\
 &\ge v_*(\max_i\beta_i-b_*)-\sigma_n c_*.
\end{align*}
Since \(\beta\in E\), \(b_*\le0\le\max_i\beta_i\), so
\[
 |\beta|\le\sqrt q\,(\max_i\beta_i-b_*).
\]
Thus \(\Phi_C\) is coercive and attains its minimum. Pairwise ties have
zero volume since \(c_{ij}\ne0\). For a bias direction \(\eta\in E\) and a real step \(h\),
differentiation of the minimum at points with a unique winning
score is justified by the bound
\(\big|\min_i(s_i+h\eta_i)-\min_i s_i\big|\le |h|\max_i|\eta_i|\).
It gives
\[
 D_\beta\Phi_C[\eta]=\sum_i\eta_i\big(v_i-V_i(C,\beta)\big),
 \qquad D_\beta\Phi_C=0\quad\Longleftrightarrow\quad V(C,\beta)=v .
\]
Both strict signs of \(s_i-s_j\) occur because \(v_i,v_j>0\).
Therefore \(|\beta_{ij}|<\ell_{ij}\). For any measurable partition
\(\Theta\) with \(V(\Theta)=v\),
\begin{align*}
 \tr(C^TN(\Theta))
   &=n\beta\cdot v-n\sum_i\int_{\Theta_i}s_i(x)\,\dd\HH^n\\
   &\le n\beta\cdot v-n\int_{\Sn^n}\min_i s_i(x)\,\dd\HH^n
    =n\Phi_C(\beta).
\end{align*}
Equality requires \(s_i(x)=\min_j s_j(x)\) for almost every \(x\in\Theta_i\).
Thus the score partition attains \(h_v(C)=n\Phi_C(\beta)\) and is the
only maximizing partition up to null sets.

\Step{Differentiation of cell integrals.}
Assume \(C\) has full rank and \(|\beta_{ij}|<\ell_{ij}\) for all
pairs. For \((B,\eta)\) as a parameter direction, set
\[
 \Omega_i(h)=\Omega_i(C+hB,\beta+h\eta),\qquad
 \psi_{ij}(x)=a_{ij}\cdot x+\eta_{ij}.
\]
The change in labels satisfies, almost everywhere,
\[
 \mathbf1_{\Omega_i(h)}-\mathbf1_{\Omega_i(0)}
 =\sum_{j\ne i}\left(
     \mathbf1_{\Omega_i(h)}\mathbf1_{\Omega_j(0)}
     -\mathbf1_{\Omega_i(0)}\mathbf1_{\Omega_j(h)}\right).
\]
Fix \(i\ne j\), take \(u=c_{ij}/\ell_{ij}\), and set \(z=s_i-s_j\).
For \(z\) near zero use the coordinates and area factors
\begin{align*}
 t(z)&=(z-\beta_{ij})/\ell_{ij},\qquad \theta\in\Sn^n\cap u^\perp,\\
 x(z,\theta)&=t(z)u+\sqrt{1-t(z)^2}\,\theta,\\
 \dd\HH^n(x)&=\rho_{ij}(z)\,\dd z\,\dd\HH^m(\theta),\qquad
 \rho_{ij}(z)=\ell_{ij}^{-1}(1-t(z)^2)^{(n-2)/2},\\
 \left.\dd\HH^m(x)\right|_{z=0}
   &=(1-t(0)^2)^{m/2}\,\dd\HH^m(\theta),\qquad
 \frac{\rho_{ij}(0)}{(1-t(0)^2)^{m/2}}=\frac1{r_{ij}} .
\end{align*}
The new score difference is \(z+h\psi_{ij}(x)\). Every
\(ij\)-transfer lies in \(|z|\le M|h|\) for \(M>\|\psi_{ij}\|_\infty\).
For \(k\notin\{i,j\}\), injectivity of \(C^T|_E\) gives
\(c_{ij},c_{ik}\) linearly independent. Hence the third ties on
the round section \(z=0\) lie in proper hyperplane sections of
dimension at most \(m-1\).

Fix a section direction \(\theta\) outside these ties. If a third
label wins at \(x(0,\theta)\), the \(ij\)-transfer is zero for small
\(|h|\). Otherwise \(i,j\) win strictly against all third labels
throughout the shrinking slab. The cut is unique in the slab
since \(\partial_z(z+h\psi_{ij}(x(z,\theta)))=1+O(|h|)>0\)
near \(z=0\), and the values at \(\pm M|h|\) have opposite signs.
Thus its position \(z_h=z_h(\theta)\) satisfies
\[
 z_h+h\psi_{ij}(x(z_h,\theta))=0,\qquad |z_h|\le M|h|,
 \qquad \frac{z_h}{h}\longrightarrow-\psi_{ij}(x(0,\theta)).
\]
Cell \(i\) occupies the side \(z<z_h\). For a continuous
weight \(f\) on \(\Sn^n\), the signed transfer divided by \(h\) is
\[
 \frac1h\int_0^{z_h} f(x(z,\theta))\rho_{ij}(z)\,\dd z
 \longrightarrow -f(x(0,\theta))\psi_{ij}(x(0,\theta))\rho_{ij}(0).
\]
For fixed small \(z_0>0\), the transfer quotients, including those
at exceptional \(\theta\), have the common absolute bound
\[
 2M\|f\|_\infty\sup_{|z|\le z_0}\rho_{ij}(z)
 \qquad (M|h|\le z_0).
\]
The strict winning pair
section represents \(\Sigma_{ij}\) up to a null set. It is a smooth
two-phase boundary, and common reduced boundary points outside third
ties belong to that section. Dominated convergence gives
\begin{equation}\label{eq:cell-derivative}
 D_{(C,\beta)}\!\left(\int_{\Omega_i(C,\beta)} f\,\dd\HH^n\right)
            [B,\eta]=-\sum_{j\ne i}\int_{\Sigma_{ij}}
                        f\,\frac{\psi_{ij}}{r_{ij}}\,\dd\HH^m .
\end{equation}
A local orthonormal frame for \(u^\perp\) fixes the integration
domain. With the same third-tie null sets at the limiting parameters,
dominated convergence gives continuity of all coordinate derivatives.
Thus the integrals are \(C^1\). The cells have finite perimeter by the
\(BV\) product rule for their finite intersections of smooth caps.

\Step{Uniqueness of the bias and the Hessian.}
At any capacity solution, \eqref{eq:cell-derivative} with \(f=1\)
gives
\[
 D_\beta V=-L[w]|_E:E\to E,\qquad w_{ij}=\HH^m(\Sigma_{ij})/r_{ij}.
\]
The edges with \(w_{ij}>0\) are exactly the adjacency edges. Hence \(D_\beta^2\Phi_C=L[w]\)
is positive definite on \(E\). Continuity gives strict convexity near
this minimizer. A second minimizer would give a constant segment from the
first, contrary to strict convexity near it. The implicit function theorem
applies to \(V(C,\beta)=v\) in the affine volume coordinates. Differentiating
this equation in direction \(B\) gives \eqref{eq:zero-flow}.
Differentiating \(h_v(C)=n\Phi_C(\beta(C))\) gives
\begin{align*}
 Dh_v(C)[B]&=-n\sum_i\int_{\Omega_i}a_i\cdot x\,\dd\HH^n
                    =\tr(N^TB),\\
 D_C N_i[B]&=n\sum_{j\ne i}\int_{\Sigma_{ij}}x\,\frac{\phi_{ij}}{r_{ij}}
                            \,\dd\HH^m,\\
 D^2h_v(C)[B,B]&=n\sum_{i<j}\int_{\Sigma_{ij}}
             \frac{(\phi_{ij}-\eta_{ij})\phi_{ij}}{r_{ij}}\,\dd\HH^m .
\end{align*}
The second line follows from \eqref{eq:cell-derivative} with weight \(x\).
The bias term in the first derivative vanishes by \(D_\beta\Phi_C=0\).
For the second derivative, \eqref{eq:zero-flow} gives
\[
 n\sum_{i<j}\eta_{ij}\int_{\Sigma_{ij}}\frac{\phi_{ij}}{r_{ij}}\,\dd\HH^m
  =n\sum_i\eta_i\sum_{j\ne i}\int_{\Sigma_{ij}}\frac{\phi_{ij}}{r_{ij}}
              \,\dd\HH^m=0 .
\]
This proves \eqref{eq:ddh}. The continuous differentiability of
\(N(\Omega(C,\beta(C)))\) proves the \(C^2\) assertion.
\end{proof}

\subsection{The partition inside the ball}

\begin{definition}[Planar interfaces in the ball]\label{def:walls}
Fix \(v\in\mathcal V_q\), a full-rank \(C:\R^D\to E\), and
\(\beta=\beta(C)\) from Lemma~\ref{lem:capacity}. Extend \(s_i\)
affinely to \(\R^D\) and set \(B^D=B_1^{\R^D}(0)\). Define
\begin{align*}
 P_i&=\{x:s_i(x)\le s_j(x)\ \forall j\},\qquad
 &P_I&=\bigcap_{i\in I}P_i \quad(\varnothing\ne I\subset\{1,\ldots,q\}),\\
 A_{ij}&=\{x\in\R^D:s_i(x)=s_j(x)\},&
 \Gamma_{ij}&=P_{\{i,j\}}\cap B^D,\\
 g_{ij}&=\HH^n(\Gamma_{ij}),&
 L_B=L_B(C,\beta)&=n\sum_{i<j}\frac{g_{ij}}{\ell_{ij}}e_{ij}e_{ij}^T .
\end{align*}
\end{definition}

Choose \(\xi\in\R^D\) with \(C\xi=-\beta\). For \(i\in I\),
\[
 P_I=\{x:c_{ij}\cdot(x-\xi)=0\ (j\in I),
              \ c_{ik}\cdot(x-\xi)\le0\ (k\notin I)\}.
\]
The affine subspace defined by the equalities has dimension \(D+1-|I|\), since
the vectors \(C^Te_{ij}\) for fixed \(i\) and \(j\in I\setminus\{i\}\)
are independent. For a proper \(I\), write \(\mathbf1_I\in\R^q\) for
its coordinate indicator. Surjectivity gives a \(w\) with
\[
 Cw=\frac{|I|}{q}\mathbf1-\mathbf1_I,\qquad
 s_k(x+tw)-s_i(x+tw)=s_k(x)-s_i(x)+t
 \quad(i\in I,\ k\notin I).
\]
Thus a short step from \(x\in P_I\cap B^D\) gives relative
interior there. On the ray up to the sphere, all comparisons
with labels outside \(I\) are strict. For \(I\) equal to all labels,
\(P_I\) is the affine subspace defined by the equalities. It follows that
\[
 g_{ij}>0\ \Longleftrightarrow\ \HH^m(\Sigma_{ij})>0,\qquad
 \HH^{D-2}(P_{\{i,j,k\}}\cap B^D)>0\
       \Longleftrightarrow\ P_{\{i,j,k\}}\cap B^D\ne\emptyset .
\]
For the converse direction for pairs, a point of \(A_{ij}\cap\Sn^n\)
where both scores are strictly below all the others can be moved
slightly into \(A_{ij}\cap B^D\), since \(r_{ij}>0\).
When \(q=2\), \(r_{12}>0\) gives a nondegenerate section of the ball.
Intersections of at least four polyhedra have dimension at most \(D-3\).

\begin{lemma}[Planar interface identities]\label{lem:wall}
Use the data of Definition~\ref{def:walls} and let
\(\xi\in\R^D\) satisfy \(C\xi=-\beta\). For the moment matrix \(N\)
and every pairwise interface \(\Sigma_{ij}\) of this partition,
\begin{equation}\label{eq:wallmoment}
 N=L_BC,\qquad
 \frac{ng_{ij}}{\ell_{ij}}=
    \int_{\Sigma_{ij}}\frac{1-\xi\cdot x}{r_{ij}}\,\dd\HH^m(x).
\end{equation}
\end{lemma}

\begin{proof}
The positive-volume integration domains are bounded convex domains with
nonempty relative interior, hence Lipschitz in their affine spaces.
The higher ties have zero measure in the boundary integrals. The constant-field
divergence theorem on \(P_i\cap B^D\), applied for each constant vector
\(a\), gives
\begin{align*}
 0&=\int_{\Omega_i}a\cdot x\,\dd\HH^n+
        \sum_{j\ne i}g_{ij}\,a\cdot c_{ij}/\ell_{ij},\\
 N_i&=n\sum_{j\ne i}(g_{ij}/\ell_{ij})(c_i-c_j)=(L_BC)^Te_i.
\end{align*}
The field \(X(x)=x-\xi\) is tangent to \(A_{ij}\) and has divergence \(n\)
there. The affine span of each planar facet contains \(\xi\), so \(X\)
has zero flux through these facets. The gradient of \(|x|^2/2\) in \(A_{ij}\) is
\(\operatorname{proj}_{c_{ij}^{\perp}}x\). At the sphere its length
is \(\sqrt{1-\beta_{ij}^2/\ell_{ij}^2}=r_{ij}/\ell_{ij}\).
Since \(x-\xi\) belongs to \(c_{ij}^\perp\), the outward unit conormal
of \(\Gamma_{ij}\) along its spherical boundary and its flux are
\[
 \mu(x)=\frac{\operatorname{proj}_{c_{ij}^{\perp}}x}{r_{ij}/\ell_{ij}},
 \qquad X\cdot\mu=\frac{\ell_{ij}}{r_{ij}}(1-\xi\cdot x).
\]
The divergence theorem in \(A_{ij}\) gives
\(ng_{ij}=\int_{\Sigma_{ij}}X\cdot\mu\,\dd\HH^m\).
If \(g_{ij}=0\), both sides of the second identity vanish.
\end{proof}

\section{Gram concavity and the sharp moment bound}\label{sec:moment}

\subsection{Covariance on a clipped sphere}

\begin{lemma}[Boundary covariance]\label{lem:cov}
Let \(d\ge2\), let \(K\subset\R^d\) be a closed convex polyhedron with
nonempty interior, and let \(R>0\), \(z\in\R^d\). Write
\(|A|=|A|_{\R^d}\) for Lebesgue volume in this proof. Assume
\(p=|K\cap B_R(z)|>0\) and
\(a_\Lambda=\HH^{d-1}(\Lambda)>0\), where \(\Lambda=K\cap\partial B_R(z)\).
For \(\bar x=a_\Lambda^{-1}\int_\Lambda x\,\dd\HH^{d-1}\) and every
\(a\in\R^d\),
\begin{equation}\label{eq:cov}
 \frac{1}{R}\int_\Lambda (a\cdot(x-\bar x))^2\,\dd\HH^{d-1}(x)
       \le p|a|^2 .
\end{equation}
\end{lemma}

\begin{proof}
\Step{A convex minimum.}
Each facet plane of \(K\) meets \(\partial B_R(z)\) in a set of zero
\(\HH^{d-1}\)-measure. Thus \(\Lambda\) contains a point of
\(\operatorname{int}K\), and \(0<p<|K|\).
For any \(z'\in\R^d\) choose \(R'>0\)
with \(|K\cap B_{R'}(z')|=p\) by continuity in the radius. Put
\[
 \mathcal A_p(K)=\{f\in L^1(K):0\le f\le1,\ \textstyle\int_K f\,\dd x=p\},
 \qquad F(z')=\inf_{f\in\mathcal A_p(K)}\int_K |x-z'|^2 f(x)\,\dd x .
\]
With \(A'=K\cap B_{R'}(z')\), the pointwise inequality
\((|x-z'|^2-(R')^2)(f-\mathbf1_{A'})\ge0\) and
\(\int_K(f-\mathbf1_{A'})\,\dd x=0\) show that \(f=\mathbf1_{A'}\) attains
the infimum. Let \(f_0,f_1\) be such minimizers at \(z_0,z_1\).
For the transport map \(T\) from \(f_0/p\) to \(f_1/p\) specified below, set
\[
 x_\lambda=(1-\lambda)x+\lambda T(x),\qquad
 z_\lambda=(1-\lambda)z_0+\lambda z_1,\qquad 0\le\lambda\le1.
\]
\emph{Displacement interpolation bound.}
Let \(\rho_0,\rho_1\in L^\infty(\R^d)\) be compactly supported
probability densities. There is a convex function whose gradient \(T\) satisfies
\(T_\#(\rho_0\,\dd x)=\rho_1\,\dd x\), with \(T\) unique
\(\rho_0\,\dd x\)-almost everywhere \cite[Theorem~A.3]{McCann}. For every \(\lambda\in[0,1]\)
the measure \(((1-\lambda)\Id+\lambda T)_\#(\rho_0\,\dd x)\) has
density \(\rho_\lambda\) and satisfies
\[
 \|\rho_\lambda\|_\infty^{-1/d}\ge
 (1-\lambda)\|\rho_0\|_\infty^{-1/d}
       +\lambda\|\rho_1\|_\infty^{-1/d}.
\]
This is \cite[Definition~1.1 and Theorem~2.3 with exponent \(+\infty\)]{McCann}.
Use \(\rho_i=f_i/p\) for \(i=0,1\). The clipped balls are
bounded and \(x_\lambda\in K\) by convexity. Thus
\[
 \|\rho_0\|_\infty=\|\rho_1\|_\infty=p^{-1}
 \ \Longrightarrow\
 \|\rho_\lambda\|_\infty\le p^{-1},\qquad
 p\rho_\lambda\in\mathcal A_p(K).
\]
Joint convexity of \(|x-z|^2\) gives
\begin{align*}
 F(z_\lambda)&\le \int_K |x_\lambda-z_\lambda|^2 f_0(x)\,\dd x\\
 &\le \int_K \big[(1-\lambda)|x-z_0|^2+
                \lambda|T(x)-z_1|^2\big]f_0(x)\,\dd x\\
 &=(1-\lambda)F(z_0)+\lambda F(z_1).
\end{align*}
\Step{Differentiation at fixed mass.}
For \(z(t)=z+ta\), vary \(R(t)\) so that \(A_t=K\cap B_{R(t)}(z(t))\)
has volume \(p\). The mass derivative with respect to \(R\) is
\(\HH^{d-1}(\Lambda)>0\). Domain differentiation across the sphere
gives the following rule for a smooth weight \(f(t,x)\) at \(t=0\).
\[
 \left.\frac{\mathrm d}{\mathrm dt}\int_{A_t} f(t,x)\,\dd x\right|_0
 =\int_{A_0}\partial_t f(0,x)\,\dd x+
  \int_\Lambda f(0,x)\left(\dot R+\frac{a\cdot(x-z)}{R}\right)\,\dd\HH^{d-1}.
\]
For the boundary term, use \(x=z+s\theta\) near \(s=R\), with
\(\theta\in\Sn^{d-1}\). For a trial \(C^1\) radius \(R(t)\), set
\(\dot R=R'(0)\). The positive radial cut solves
\begin{align*}
 |s_t\theta-ta|^2&=R(t)^2,\\
 s_t&=t\,a\cdot\theta+
     \sqrt{R(t)^2-t^2\bigl(|a|^2-(a\cdot\theta)^2\bigr)}
   =R+t(\dot R+a\cdot\theta)+o(t).
\end{align*}
The remainder is uniform in \(\theta\). Divide the signed
integral of \(s^{d-1}\mathbf1_K(z+s\theta)f(0,z+s\theta)\) from \(R\)
to \(s_t\) by \(t\). Its quotient is bounded uniformly in \(\theta\),
and \(\mathbf1_K\) is locally constant off the null facet sections.
Dominated convergence gives the boundary term. Differentiation of
\(f(t,x)\) gives the bulk term.
The same argument gives continuous partial derivatives in \(z,R\)
by parametrization of their moving spheres. The implicit function theorem gives
\(R(t)\), and the rule with \(f=1\) gives
\[
 0=\HH^{d-1}(\Lambda)
        \left(\dot R+\frac{a\cdot(\bar x-z)}{R}\right),\qquad
 \dot R+\frac{a\cdot(x-z)}R=\frac{a\cdot(x-\bar x)}R.
\]
In differentiating \(F(z(t))=\int_{A_t}|x-z(t)|^2\,\dd x\), the boundary
term is \(R(t)^2\,\frac{\mathrm d}{\mathrm dt}|A_t|=0\).
Consequently
\begin{align*}
 \frac{\mathrm d}{\mathrm dt}F(z(t))
   &=-2\int_{A_t} a\cdot(x-z(t))\,\dd x,\\
 \left.\frac{\mathrm d^2}{\mathrm dt^2}F(z(t))\right|_0
   &=2p|a|^2-\frac2R\int_\Lambda
            (a\cdot(x-z))(a\cdot(x-\bar x))\,\dd\HH^{d-1}\\
   &=2p|a|^2-\frac2R\int_\Lambda(a\cdot(x-\bar x))^2\,\dd\HH^{d-1}.
\end{align*}
In the last line the term with \(a\cdot(\bar x-z)\) integrates to zero.
Convexity makes the last expression nonnegative, proving \eqref{eq:cov}.
\end{proof}

\subsection{Removing interface fluxes by rotations}

\begin{definition}[Oriented interface flux]\label{def:flux}
For the capacity partition in Lemma~\ref{lem:capacity}, let
\(\mathcal E=\{(i,j):i<j,\ \HH^m(\Sigma_{ij})>0\}\). Give
\(\R^{\mathcal E}\) its coordinate inner product, and extend edge
functions by \(j_{ji}=-j_{ij}\) and by zero on absent edges.
The circulation space is
\[
 \mathcal Z=\Bigl\{j\in\R^{\mathcal E}:
             \sum_{k\ne i}j_{ik}=0\quad(1\le i\le q)\Bigr\}.
\]
For the variation \(B\) in that lemma set
\[
  j_{ij}(B)=\int_{\Sigma_{ij}}\frac{\phi_{ij}}{r_{ij}}\,\dd\HH^m.
\]
With the sign convention of \eqref{eq:cell-derivative}, the volume
variation is \(-\sum_{j\ne i}j_{ij}(B)\) in cell \(i\).
Equation \eqref{eq:zero-flow} therefore makes \(j(B)\) a circulation.
For a skew-adjoint operator \(A:\R^D\to\R^D\), write
\(B_A\) for the matrix with rows \((Ac_i)^T\), and put
\(\phi_{ij}^A(x)=(Ac_{ij})\cdot x\).
\end{definition}

With rows viewed as transposes of column vectors,
\(C(t)=C\exp(-tA)\) and \(B_A=-CA\). In particular,
\(B_AC^T+CB_A^T=0\). The cells rotate by \(\exp(tA)\).
By uniqueness of the bias, \(\beta\) is constant on this rotation.
So are \(g_{ij}\) and \(\ell_{ij}\). The derivative of \(N=L_BC\)
along the rotation is \(D_C N[B_A]=L_B B_A\). Combining
\eqref{eq:dh} with the polarization of \eqref{eq:ddh} gives
\begin{align*}
 \frac1n D^2h_v(C)[B_A,B]
  &=\frac1n\tr(B^T L_B B_A)
   =\sum_{i<j}\frac{g_{ij}}{\ell_{ij}}\, a_{ij}\cdot Ac_{ij},
\end{align*}
\begin{equation}\label{eq:cross}
 \sum_{i<j}\int_{\Sigma_{ij}}\frac{\phi_{ij}\phi^A_{ij}}{r_{ij}}\,\dd\HH^m
 =\sum_{i<j}\frac{g_{ij}}{\ell_{ij}}\,a_{ij}\cdot Ac_{ij}.
\end{equation}

\begin{lemma}[Realizing circulations]\label{lem:rotation}
Let \(v\in\mathcal V_q\) and let \(C:\R^D\to E\) have full rank.
For the circulation space of this partition,
\[
 \{j(B_A):A:\R^D\to\R^D,\ A^T=-A\}=\mathcal Z .
\]
\end{lemma}

\begin{proof}
\Step{The map on edge vectors.}
For an oriented triangle \(\tau=(i,j,k)\) its boundary in the edge
space of the complete graph is \(b_\tau=[i,j]+[j,k]+[k,i]\),
with \([j,i]=-[i,j]\). Let
\(J_{ij}(A)=c_i\cdot Ac_j\) and \(Y_{ijk}=P_{\{i,j,k\}}\cap B^D\).
Extend \(j(B_A)\) by zero to the complete graph.
In that graph \(J(A)\) is a circulation since \(J_{ji}(A)=-J_{ij}(A)\)
and \(\sum_j J_{ij}(A)=c_i\cdot A\sum_j c_j=0\).
Write \(|u\wedge v|^2=|u|^2|v|^2-(u\cdot v)^2\). Then
\begin{equation}\label{eq:cycle}
 j(B_A)=T J(A),\qquad
 T=\sum_\tau w_\tau b_\tau b_\tau^T,\qquad
 w_\tau=\frac{\HH^{D-2}(Y_{ijk})}{|c_{ij}\wedge c_{jk}|}.
\end{equation}
Sum over one orientation of each unoriented triple. The constant field
\(Ac_{ij}/\ell_{ij}\) is tangent to \(A_{ij}\) and has zero divergence.
At the facet along \(Y_{ijk}\), the outward unit conormal
is the normalized projection of \(c_{ik}\) onto \(c_{ij}^\perp\).
Its flux density is
\[
 \frac{(Ac_{ij})\cdot c_{ik}}{|c_{ij}\wedge c_{ik}|}
 =-\frac{J_{ij}(A)+J_{jk}(A)+J_{ki}(A)}{|c_{ij}\wedge c_{jk}|}.
\]
The denominator is \(\ell_{ij}
|\operatorname{proj}_{c_{ij}^{\perp}}c_{ik}|\), which equals
\(|c_{ij}\wedge c_{jk}|\) by \(c_{ik}=c_{ij}+c_{jk}\).
On the spherical boundary, the conormal from Lemma~\ref{lem:wall}
gives flux density \(\phi^A_{ij}/r_{ij}\). Ties of four or more
scores have zero facet measure. Applying the divergence theorem
on \(\Gamma_{ij}\) with \(g_{ij}>0\) gives
\[
 0=j_{ij}(B_A)-\sum_{k\notin\{i,j\}}
   \frac{\HH^{D-2}(Y_{ijk})}{|c_{ij}\wedge c_{jk}|}
    (J_{ij}(A)+J_{jk}(A)+J_{ki}(A)).
\]
All terms are zero on absent edges. This is \eqref{eq:cycle} in
the edge coordinates of the complete graph. The product
\(b_\tau b_\tau^T\) is independent of the orientation.
\Step{The cycle space of the adjacency graph.}
The adjacency homology argument for regular ball clusters appears in
\cite[Proposition~8.11]{MNstructure}. For the present affine cells, choose \(0<s<1\) so that \(\overline B_s^{\R^D}(0)\) meets every
nonempty \(P_I\cap B^D\). There are finitely many \(I\), so such
an \(s\) exists. Set \(K_i=P_i\cap\overline B_s^{\R^D}(0)\) and
\[
 U_i=\{x:\dist(x,K_i)<\varepsilon\},\qquad
 d_I=\min_{x\in\R^D}\max_{i\in I}\dist(x,K_i)
 \quad(I\ne\varnothing).
\]
Each \(K_i\) is nonempty and compact. The function in the minimum
is coercive, so \(d_I>0\) if the intersection of the \(K_i\) in \(I\)
is empty. Choose \(\varepsilon>0\) below every positive \(d_I\).
Then the intersections of the \(U_i\) have the same pattern as
those of the \(K_i\), and
\[
 \min_i\dist(x,K_i)=\dist(x,\overline B_s^{\R^D}(0)),\qquad
 \bigcup_i U_i=B_{s+\varepsilon}^{\R^D}(0).
\]
By the nerve theorem \cite[Corollary~4G.3]{Hatcher}, a paracompact
space is homotopy equivalent to the nerve of an open cover whose
nonempty finite intersections are contractible. Here
those intersections are convex, and the covered space is a ball.
Thus \(H_1(\mathcal N;\R)=0\) for the nerve \(\mathcal N\). Write \(\partial_a\) for
the simplicial boundary operator on real \(a\)-chains. With the boundary
convention \(\partial_1[i,j]=e_j-e_i\), the \(i\)-th coordinate of
\(\partial_1 j\) is \(-\sum_{j'\ne i}j_{ij'}\).
The edges are the pairs with \(g_{ij}>0\). By the relative openness
at triple intersections in Section~\ref{sec:capacity}, the triangles
are exactly the triples with \(w_\tau>0\). Therefore
\[
 \mathcal Z=\ker\partial_1
   =\operatorname{im}\partial_2
   =\operatorname{span}\{b_\tau:w_\tau>0\},\qquad
 j^TTj=\sum_\tau w_\tau(b_\tau^Tj)^2 .
\]
In particular \(T:\mathcal Z\to\mathcal Z\) is positive definite,
since a \(j\in\mathcal Z\) orthogonal to all these generators is zero.

\Step{Lifting from the graph to a skew operator.}
Given \(j\in\mathcal Z\), solve \(TJ=j\) in \(\mathcal Z\).
Extend \(J\) by zero on absent edges and regard it as a skew matrix
with \(J_{ji}=-J_{ij}\) and \(J_{ii}=0\). Its row sums vanish, so
\(J\mathbf1=0\) and \(J\) restricts to an operator on \(E\).
Set \(G=CC^T|_E>0\). The operator
\[
 A=C^TG^{-1}JG^{-1}C,\qquad A^T=-A,\qquad
 (CAC^T)|_E=GG^{-1}JG^{-1}G=J|_E
\]
also satisfies \(CAC^T\mathbf1=0\). Hence the matrix of \(J(A)\)
is \(J\), and \eqref{eq:cycle} gives \(j(B_A)=j\).
\end{proof}

\subsection{Gram concavity}

Here \(2\le q\le D+1\) and \(v\in\mathcal V_q\). For \(G=CC^T\)
on \(E\), let \(\widetilde h_v(G)=h_v(C)\).
If \(CC^T=C'C'^T=G\), the map \(C^Tz\mapsto C'^Tz\)
is an isometry of the row spans because both squared norms equal
\(z^TGz\). An orthogonal extension to \(\R^D\) and \eqref{eq:h}
give \(h_v(C)=h_v(C')\).
For \(G>0\), the same orthogonal map \(R\) gives
\[
 C'=CR^T,\qquad \beta(C')=\beta(C),\qquad
 \Gamma'_{ij}=R\Gamma_{ij},\qquad \ell'_{ij}=\ell_{ij}.
\]
Indeed \(s_i'(Rx)=s_i(x)\) with the same bias, and
Lemma~\ref{lem:capacity} gives bias uniqueness. In particular \(g_{ij}\)
and \(L_B\) depend only on \(v,G\).
Since \(\dim E=q-1\le D\), choose an isometric embedding
\(\iota:E\hookrightarrow\R^D\). For every \(G\ge0\) on \(E\),
\(C=G^{1/2}\iota^T\) satisfies \(CC^T=G\).

\begin{proposition}[Gram Hessian]\label{prop:gram}
Fix \(2\le q\le D+1\) and \(v\in\mathcal V_q\).
The function \(\widetilde h_v\) is continuous and concave on the
positive semidefinite cone of \(E\). For \(G>0\), take the data
\(g_{ij},\ell_{ij},L_B\) of any factor \(CC^T=G\) at capacity \(v\).
On the positive definite cone, \(\widetilde h_v\in C^2\), with gradient
\(L_B/2\) for the inner product \(\langle H_1,H_2\rangle=\tr(H_1H_2)\). For each self-adjoint \(H:E\to E\),
\begin{equation}\label{eq:gramhess}
 D^2\widetilde h_v(G)[H,H]\le
 -\frac n4\sum_{i<j}\frac{g_{ij}}{\ell_{ij}^3}(e_{ij}^T H e_{ij})^2 .
\end{equation}
\end{proposition}

\begin{proof}
The positive square root is smooth for \(G>0\). Indeed,
the differential of \(S\mapsto S^2\) at \(S=G^{1/2}\) maps \(X\)
to \(SX+XS\), whose \(ij\) entry in an eigenbasis of \(S\) is
\((s_i+s_j)X_{ij}\) with \(s_i+s_j>0\). The inverse function theorem
applies on the space of symmetric matrices. Therefore
\(C=G^{1/2}\iota^T\) and Lemma~\ref{lem:capacity} give \(C^2\) regularity.
For \(G>0\) choose \(B\) with \(H=BC^T+CB^T\), for instance
\(B=\tfrac12 H G^{-1}C\). By Lemma~\ref{lem:rotation} choose
\(A\) with \(j(B_A)=j(B)\). Put \(B'=B-B_A\),
\(a'_{ij}=a_{ij}-Ac_{ij}\), and \(\phi'_{ij}=\phi_{ij}-\phi_{ij}^A\).
Since \(r_{ij}\) is constant on \(\Sigma_{ij}\),
\(\int_{\Sigma_{ij}}\phi'_{ij}\,\dd\HH^m=0\).
Consider the quadratic form \(\mathcal D(B)\) given by
\begin{equation}\label{eq:defectwall}
 \mathcal D(B)=\sum_{i<j}\left(
       \frac{g_{ij}}{\ell_{ij}}|a_{ij}|^2
       -\int_{\Sigma_{ij}}\frac{\phi_{ij}^2}{r_{ij}}\,\dd\HH^m\right).
\end{equation}
Equation \eqref{eq:cross} gives \(\mathcal D(B,B_A)=0\) for its
polarization, including \(\mathcal D(B_A,B_A)=0\). Thus
\(\mathcal D(B')=\mathcal D(B)\).
Fix \(i<j\) with \(g_{ij}>0\). The direction space of \(A_{ij}\)
is \(c_{ij}^\perp\), and \(\dim A_{ij}=n\).
The polyhedron \(P_{\{i,j\}}\) has nonempty relative interior in \(A_{ij}\)
because \(\HH^n(P_{\{i,j\}}\cap B^D)=g_{ij}>0\).
The section \(A_{ij}\cap B^D\) is an \(n\)-ball of radius \(r_{ij}/\ell_{ij}\).
Its intersection with \(P_{\{i,j\}}\) has volume \(g_{ij}\).
The boundary sphere meets \(P_{\{i,j\}}\) in \(\Sigma_{ij}\) up to
\(\HH^m\)-null third ties, and \(\HH^m(\Sigma_{ij})>0\) by the adjacency
equivalence in Section~\ref{sec:capacity}.
Set \(\bar x_{ij}=\HH^m(\Sigma_{ij})^{-1}\int_{\Sigma_{ij}}x\,\dd\HH^m\).
Then \(\phi'_{ij}(x)=a'_{ij}\cdot(x-\bar x_{ij})\) by the zero-mean identity.
Apply Lemma~\ref{lem:cov} in \(A_{ij}\) with \(d=n\), \(K=P_{\{i,j\}}\),
\(R=r_{ij}/\ell_{ij}\), \(p=g_{ij}\) and the tangential projection
of \(a'_{ij}\). This gives
\[
 \int_{\Sigma_{ij}}\frac{(\phi'_{ij})^2}{r_{ij}}\,\dd\HH^m
  \le \frac{g_{ij}}{\ell_{ij}}\,
          |\operatorname{proj}_{c_{ij}^{\perp}} a'_{ij}|^2 .
\]
Since \(Ac_{ij}\perp c_{ij}\), we obtain
\begin{align*}
 |a'_{ij}|^2-|\operatorname{proj}_{c_{ij}^\perp}a'_{ij}|^2
   &=\ell_{ij}^{-2}(a'_{ij}\cdot c_{ij})^2
    =\ell_{ij}^{-2}(a_{ij}\cdot c_{ij})^2,\\
 \mathcal D(B)&=\mathcal D(B')\ge
     \sum_{i<j}\frac{g_{ij}}{\ell_{ij}^3}(a_{ij}\cdot c_{ij})^2 .
\end{align*}
Write \(G(t)=(C+tB)(C+tB)^T=G+tH+t^2BB^T\).
The first and second derivatives along \(C+tB\) give
\begin{align*}
 Dh_v(C)[B]&=\tr(B^TL_BC)
            =\tfrac12\tr\!\big(L_B(BC^T+CB^T)\big),\\
 \left.\frac{\mathrm d^2}{\mathrm dt^2}
     \big((C+tB)(C+tB)^T\big)\right|_{0}&=2BB^T,\\
 D^2\widetilde h_v(G)[H,H]
   &=D^2 h_v(C)[B,B]-\tr(L_BBB^T)=-n\mathcal D(B).
\end{align*}
Here \(D\widetilde h_v(G)[2BB^T]=\tr(L_BBB^T)\) uses the
gradient \(L_B/2\) from the first line. The identities
\[
 e_{ij}^THe_{ij}=2a_{ij}\cdot c_{ij},\qquad
 \tr(L_BBB^T)=n\sum_{i<j}\frac{g_{ij}}{\ell_{ij}}|B^Te_{ij}|^2 .
\]
give \eqref{eq:gramhess}. With
\(\|A\|_F=(\tr(A^TA))^{1/2}\), the definition \eqref{eq:h} yields
\[
 \|N(\Omega)\|_F\le n\Bigl(\sum_i v_i^2\Bigr)^{1/2},\qquad
 |h_v(C)-h_v(C')|\le n\Bigl(\sum_i v_i^2\Bigr)^{1/2}\|C-C'\|_F .
\]
The square root is continuous on \(G\ge0\).
Approximate each endpoint by \(G+\varepsilon\Id_E>0\) to extend
concavity to the closed cone.
\end{proof}

\subsection{Standard spherical clusters and their profile}\label{sec:standard}

\begin{definition}[Lorentz realization]\label{def:lorentz}
Use the Lorentz form on \(\R^D\times\R\) and the light-cone lift
\[
 \langle(x,t),(z,s)\rangle_L=x\cdot z-ts,\qquad
 Z(x)=(x,1),\quad x\in\Sn^n.
\]
Write \(O^+(D,1)\) for the linear isometries of this form preserving
the future light cone \(\{(x,t):|x|=t>0\}\). For \(M\in O^+(D,1)\) let \(\alpha_M(x)>0\)
be the time coordinate of \(MZ(x)\). Its sphere map \(\varphi_M\)
is defined by
\[
 MZ(x)=\alpha_M(x)Z(\varphi_M(x)).
\]
The boundary action \(M\mapsto\varphi_M\) of \(O^+(D,1)\)
identifies it with the Möbius group of \(\Sn^n\), allowing
orientation reversal \cite[\S10.1]{MNstructure}.
\end{definition}

For \(u\in T_x\Sn^n\), differentiating the defining identity and using
\(\langle Z,Z\rangle_L=\langle Z,\mathrm dZ\rangle_L=0\) yields
\[
 |u|^2=\langle M\,\mathrm dZ(u),M\,\mathrm dZ(u)\rangle_L
       =\alpha_M(x)^2|\mathrm d\varphi_M(u)|^2 .
\]
Thus the length factor is \(\alpha_M^{-1}\).

For projection from \(p\in\Sn^n\), elementary inversion gives,
for \(z\in p^\perp\),
\begin{equation}\label{eq:stereo-scale}
 x(z)=\frac{2z+(|z|^2-1)p}{1+|z|^2},\qquad
 \ell_p(x)=1-p\cdot x,\qquad
 \frac{Z(x(z))}{\ell_p(x(z))}
  =\left(z+\frac{|z|^2-1}{2}p,\frac{1+|z|^2}{2}\right).
\end{equation}
For a direction \(w\in p^\perp\), the derivative of the right side
is \((w+(z\cdot w)p,z\cdot w)\), of Lorentz square \(|w|^2\).
The Lorentz square of the derivative on the left is
\(|D x(z)[w]|^2/\ell_p(x(z))^2\), since \(Z\) is null and orthogonal
to its derivative. Thus the inverse projection has length factor
\(\ell_p(x(z))=2/(1+|z|^2)\). If \(p'=\varphi_M(p)\) and \(a=\alpha_M(p)\),
then
\[
 \ell_{p'}(\varphi_M(x))
 =-\langle MZ(p)/a,MZ(x)/\alpha_M(x)\rangle_L
 =\frac{\ell_p(x)}{a\alpha_M(x)} .
\]
Consequently the map from \(p^\perp\) to \((p')^\perp\) induced by
\(\varphi_M\) has constant length factor
\[
 \frac{\ell_p(x)\alpha_M(x)^{-1}}{\ell_{p'}(\varphi_M(x))}=a .
\]
It is bijective, so comparing the lengths of paths in both
directions gives a similarity. Taking \(p\) in the exterior chamber of
\(S_0\) gives the equivalence of the two projection constructions in
Definition~\ref{def:standard}.

For spatial sites \(c_i\in\R^D\) and bias parameters
\(\kappa_i\in\R\), let \(U_i=(c_i,-\kappa_i)\in\R^D\times\R\).
The score transforms according to
\[
 \langle U_i,Z(x)\rangle_L=c_i\cdot x+\kappa_i,\qquad
 \langle MU_i,Z(\varphi_M(x))\rangle_L
       =\alpha_M(x)^{-1}\langle U_i,Z(x)\rangle_L .
\]
Since the multiplier is positive and independent of \(i\), the winning
label is preserved under this transformation. 

\paragraph{Model results of Milman and Neeman.}
We use their curvature convention. On the interface oriented from
label \(i\) to \(j\), the curvature is the trace of the derivative
of the unit normal on tangent vectors, divided by \(m\).
In \cite[Definition~1.3]{MNplateau}, a spherical Voronoi \(q\)-cluster
on \(\Sn^n\) has parameters \(c_i\in\R^D\) and \(\kappa_i\in\R\),
normalized by \(\sum_i c_i=0\) and \(\sum_i\kappa_i=0\). They satisfy
both conditions
\[
 \Omega_i=\operatorname{int}\{x\in\Sn^n:
        c_i\cdot x+\kappa_i\le c_j\cdot x+\kappa_j\ \ \forall j\},
\]
and each nonempty interface \(\Sigma_{ij}\) lies on an oriented geodesic
sphere \(S_{ij}\) of curvature \(\kappa_i-\kappa_j\) and quasi-center \(c_i-c_j\).
For a geodesic sphere of curvature \(b\), its quasi-center is
\(\nu(x)-b x\), with \(\nu(x)\) its chosen unit normal at \(x\).
Here are the three results for \(2\le q\le n+2\).

\begin{itemize}
\item \cite[Proposition~3.38]{MNplateau} states that for a spherical
Voronoi \(q\)-cluster with centered matrix \(C\) and bias \(\kappa\),
the following are equivalent: the cluster is standard, every
\(\Sigma_{ij}\) with \(i<j\) is nonempty, and the Gram identity
\[
 CC^T=\tfrac12\Id_E+\kappa\kappa^T .
\]
holds on \(E\).
\item \cite[Lemma~3.39]{MNplateau} states that for each
\(\kappa\in E\) there is a standard spherical \(q\)-cluster
whose interface \(ij\) has curvature \(\kappa_i-\kappa_j\).
It is unique up to an orthogonal map of \(\R^{n+1}\) respecting
the chamber labels.
\item \cite[Lemma~3.40]{MNplateau} states that for every
\(w\in(0,\infty)^q\) with \(\sum_i w_i=1\) there is a standard
spherical \(q\)-cluster with \(i\)-th volume \(w_i\) in the
probability normalization. It is unique up to an orthogonal
map of \(\R^{n+1}\) respecting the chamber labels.
\end{itemize}

\begin{lemma}[Spherical model profile]\label{lem:standard}
Let \(n\ge2\) and \(2\le q\le n+2\). For each \(v\in\mathcal V_q\)
there is a standard cluster \(S(v)=S_{\Sn^n}(v)\) with \(V(S(v))=v\).
It is unique up to label-preserving spherical isometry and null sets.
Write \(C_s\) for its centered site matrix, \(\kappa(v)\in E\)
for its centered curvature parameters, and put
\(L_s(v)=L_B(C_s,\kappa(v))\), \(N_s=N(S(v))\), and \(P_s(v)=P_{\Sn^n}(S(v))\).
Then all the planar interface areas \(g_{ij}\) of the standard cluster are
positive, \(L_s|_E>0\), \(P_s\) is smooth, and
\begin{align}
 G_s&=\tfrac12\Id_E+\kappa\kappa^T,\qquad
 N_s=L_sC_s,\qquad P_s=\tr(L_sG_s),                       \label{eq:model}\\
 \nabla_vP_s&=m\kappa,\qquad D_v^2P_s=-m L_s^{-1}.        \label{eq:modelhess}
\end{align}
Here \(G_s=C_sC_s^T\). The gradient and Hessian are taken in the affine volume space
with tangent space \(E=T_v\mathcal V_q\) and the induced Euclidean metric.
The profile extends continuously to \(\overline{\mathcal V_q}\).
At a boundary point \(v\), let \(I=\{i:v_i>0\}\) and denote
the standard perimeter on these labels by \(P_{s,I}\). Then
\[
 P_s(v)=P_{s,I}\bigl((v_i)_{i\in I}\bigr).
\]
For \(|I|=1\) it is \(0\), the perimeter of the single cell \(\Sn^n\).
\end{lemma}

\begin{proof}
Apply the cited model results at \(w=v/\sigma_n\).
The identity for \(G_s=\tfrac12\Id_E+\kappa\kappa^T>0\)
implies that \(C_s\) has full rank and gives
\[
 \ell_{ij}^2=e_{ij}^T G_s e_{ij}=1+\kappa_{ij}^2,\qquad r_{ij}=1 .
\]
Its bias \(\kappa\) is the capacity bias by
Lemma~\ref{lem:capacity}. Lemma~\ref{lem:wall} gives \(N_s=L_sC_s\).

For \(\xi=-C_s^TG_s^{-1}\kappa\), we have \(C_s\xi=-\kappa\) and
\(|\xi|^2=|\kappa|^2/(1/2+|\kappa|^2)<1\).
All scores agree at \(\xi\in B^D\). Hence each \(P_{\{i,j\}}\)
meets \(B^D\), and \(\Gamma_{ij}\) contains a relatively open
subset of \(A_{ij}\), giving \(g_{ij}>0\).

For \(a\in\R^D\) near zero take \(y=(a,\sqrt{1+|a|^2})\) and
the Lorentz transformation \(g_y\) in \eqref{eq:orbit-boost}.
The length factor on \(\Sn^n\) is \((\sqrt{1+|a|^2}-a\cdot x)^{-1}\).
Write \(v(a)=V(\varphi_{g_y}(S(v)))\).
Differentiation under the volume integral gives
\[
 Dv(0)[b]=\left(n\int_{S_i(v)}b\cdot x\,\dd\HH^n(x)\right)_{i=1}^q
         =-N_s b=-L_s C_s b \qquad (b\in\R^D).
\]
Restrict to \(a\in(\ker C_s)^\perp\), where \(Dv(0)\) is an isomorphism
onto \(E\). The inverse function theorem gives smooth local volume
coordinates. Since \(\varphi_{g_y}(S(v))\) is standard and its perimeter
is smooth in \(a\) by the area formula, \(P_s\) is smooth near \(v\).

The standard cluster is \(3\)-Plateau by
\cite[Corollary~3.37]{MNplateau}, and \(C_s\xi=-\kappa\) gives the
compatibility parameter in their Definition~3.44.
For \(|\xi|<1\), the weight \(1-\xi\cdot x\) is positive.
In the normalization \(w=v/\sigma_n\), let \(F_s\) be Milman and
Neeman's conformal-to-volume operator and
\(I_{\mathrm{mod}}(w)=P_s(\sigma_n w)/\sigma_n\) their model profile.
Proposition~7.23 and equations~(7.7)--(7.8) in the proof of
Proposition~7.25 of \cite{MNplateau} give
\begin{align*}
 F_s&=\frac1{\sigma_n}\sum_{i<j}
       \left(\int_{\Sigma_{ij}}(1-\xi\cdot x)\,\dd\HH^m(x)\right)e_{ij}e_{ij}^T>0,\\
 I_{\mathrm{mod}}&=\tr(F_sG_s),\qquad
 \nabla_w I_{\mathrm{mod}}=m\kappa,\qquad
 D_w^2 I_{\mathrm{mod}}=-m F_s^{-1}.
\end{align*}
The second identity of Lemma~\ref{lem:wall}, with \(r_{ij}=1\), gives
\(F_s=L_s/\sigma_n\). The chain rule gives
\(\nabla_w I_{\mathrm{mod}}=\nabla_vP_s\) and
\(D_w^2 I_{\mathrm{mod}}=\sigma_n D_v^2P_s\).
Substituting these identities yields \eqref{eq:model}--\eqref{eq:modelhess}.

\Step{Limits of the cells.}
For
\(v\in\mathcal V_q\) and \(b=\kappa_{ij}>0\), the score comparison
with label \(j\) places \(S_i(v)\) in the cap centered at
\(-c_{ij}/|c_{ij}|\) of angular radius
\(\arccos(b/\sqrt{1+b^2})=\arctan(1/b)\le b^{-1}\).
In spherical polar coordinates this gives
\begin{equation}\label{eq:cap}
 v_i\le \sigma_{n-1}\int_0^{\arctan(1/b)}\sin^{n-1}t\,\dd t
       \le \frac{\sigma_{n-1}}{n}\,b^{-n}.
\end{equation}

Let \(v^{(\ell)}\in\mathcal V_q\) tend to
\(v^\ast\in\overline{\mathcal V_q}\setminus\mathcal V_q\).
Use the superscript \((\ell)\) for the parameters and scores of
\(S(v^{(\ell)})\).
Set \(I=\{i:v_i^\ast>0\}\), choose \(i_0\in I\), and write
\(b_j^{(\ell)}=\kappa_j^{(\ell)}-\kappa_{i_0}^{(\ell)}\).
For \(\varepsilon=\tfrac12\min_{i\in I}v_i^\ast>0\) we have
\(v_i^{(\ell)}\ge\varepsilon\) for \(i\in I\) and all large \(\ell\).
Applying \eqref{eq:cap} to positive differences
\(\kappa_{i_0}^{(\ell)}-\kappa_j^{(\ell)}\) and
\(\kappa_i^{(\ell)}-\kappa_{i_0}^{(\ell)}\) gives
\[
 b_j^{(\ell)}\ge -M\quad(1\le j\le q),\qquad
 |b_i^{(\ell)}|\le M\quad(i\in I),\qquad
 M=\left(\frac{\sigma_{n-1}}{n\varepsilon}\right)^{1/n}.
\]
From any subsequence extract a further one, still indexed by \(\ell\),
such that
\[
 b_j^{(\ell)}\longrightarrow b_j^\infty\in[-M,+\infty],\qquad
 T=\{j:b_j^\infty<+\infty\}\supset I.
\]
For \(i\in T\setminus\{i_0\}\), \eqref{eq:model} gives
\[
 |c_i^{(\ell)}-c_{i_0}^{(\ell)}|^2=1+(b_i^{(\ell)})^2 .
\]
After further extraction these relative site vectors converge.
Subtract the averages over \(T\), writing
\[
 \widehat c_i^{(\ell)}=c_i^{(\ell)}-\frac1{|T|}\sum_{h\in T}c_h^{(\ell)},
 \qquad
 \widehat\kappa_i^{(\ell)}=\kappa_i^{(\ell)}
             -\frac1{|T|}\sum_{h\in T}\kappa_h^{(\ell)}
 \quad(i\in T).
\]
Both sets of centered parameters thus converge. If
\(a\in E_T=\{a\in\R^T:\sum_{i\in T}a_i=0\}\), let \(a^{\rm ext}\in E\)
denote its extension by zero. With \(\widehat C^{(\ell)}\) the matrix
of the centered sites on \(T\), \eqref{eq:model} gives
\[
 \big|(\widehat C^{(\ell)})^Ta\big|^2
 =\big|(C_s^{(\ell)})^Ta^{\rm ext}\big|^2
 =\tfrac12|a|^2+\big(a\cdot\widehat\kappa^{(\ell)}\big)^2 .
\]
Write \((\widehat C^\infty,\widehat\kappa^\infty)\) for the limiting
centered parameters. They satisfy the same Gram identity on \(E_T\).

Write \(\widehat s_i^{(\ell)}(x)=\widehat c_i^{(\ell)}\cdot x+
\widehat\kappa_i^{(\ell)}\) and use \(\widehat\Omega_i^{(\ell)}\) for the
strict winning cell among these \(T\) scores. Set
\(\widehat\Omega^{(\ell)}=(\widehat\Omega_i^{(\ell)})_{i\in T}\) and
use \(\infty\) in place of \(\ell\) for the limiting objects.
If \(|T|\ge2\), the limiting parameters have the same Gram
matrix as the standard cluster at \(\widehat\kappa^\infty\)
\cite[Lemma~3.39]{MNplateau}. By the row-span isometry in
Section~\ref{sec:moment}, the limit is standard and has positive
cell volumes. For \(|T|=1\) the limit is the single cell \(\Sn^n\).
Away from the limiting pair ties, which are null since all
pair differences are nonzero, the winning label is eventually constant.
Dominated convergence gives
\[
 \big\|\mathbf1_{\widehat\Omega_i^{(\ell)}}-
         \mathbf1_{\widehat\Omega_i^\infty}\big\|_{L^1(\Sn^n)}\to0
 \qquad(i\in T).
\]

For \(j\notin T\) and large \(\ell\), deleting score \(s_j^{(\ell)}\)
can affect the partition only in the cap
\begin{align*}
 K_j^{(\ell)}
 &:=\{x\in\Sn^n:s_j^{(\ell)}(x)\le s_{i_0}^{(\ell)}(x)\}
   =\{x\in\Sn^n:p_j^{(\ell)}\cdot x\ge\cos\delta_j^{(\ell)}\},\\
 p_j^{(\ell)}&=-\frac{c_{ji_0}^{(\ell)}}{|c_{ji_0}^{(\ell)}|},
 \qquad
 \delta_j^{(\ell)}=\arctan(1/b_j^{(\ell)})\longrightarrow0 .
\end{align*}
Let \(U_\ell=\bigcup_{j\notin T}K_j^{(\ell)}\).
Off \(U_\ell\) the omitted scores are strictly larger than
\(s_{i_0}^{(\ell)}\), and centering on \(T\) preserves score differences.
Consequently,
\[
 \HH^n(U_\ell)\le\frac{\sigma_{n-1}}n\sum_{j\notin T}(\delta_j^{(\ell)})^n
     \longrightarrow0,\qquad
 \big|\HH^n(\widehat\Omega_i^{(\ell)})-v_i^{(\ell)}\big|
      \le\HH^n(U_\ell)\quad(i\in T).
\]
In particular \(v_i^\ast=\HH^n(\widehat\Omega_i^\infty)>0\) for each
\(i\in T\). Thus \(T=I\).

\Step{Interface area in the deleted caps.}
Let \(Q\) be any round \(m\)-sphere of radius \(R>0\) in an affine
\((m+1)\)-plane of \(\R^D\), and let \(\overline B_\delta(p)\) be a
closed Euclidean ball of radius \(\delta>0\). If \(R\le2\delta\),
\[
 \HH^m(Q\cap\overline B_\delta(p))
 \le \HH^m(Q)=\sigma_m R^m\le 2^m\sigma_m\delta^m.
\]
If \(R>2\delta\) and the intersection is nonempty, choose
\(y\in Q\cap\overline B_\delta(p)\). For \(z\) in the intersection
let \(\vartheta(y,z)\) be the angle between \(y\) and \(z\) at the
center of \(Q\). The chord formula gives
\[
 2R\sin\bigl(\vartheta(y,z)/2\bigr)=|z-y|\le2\delta,\qquad
 \vartheta(y,z)\le2\arcsin(\delta/R)\le\pi\delta/R .
\]
The last bound uses the convexity bound \(\arcsin t\le\pi t/2\) on
\([0,1]\). Therefore
\[
 \HH^m(Q\cap\overline B_\delta(p))
 \le R^m\sigma_{m-1}\int_0^{\pi\delta/R}\sin^{m-1}t\,\dd t
 \le \frac{\pi^m\sigma_{m-1}}m\,\delta^m .
\]
It follows that for all \(R,\delta>0\),
\[
 \HH^m(Q\cap\overline B_\delta(p))\le A_m\delta^m,\qquad
 A_m=\max\{2^m\sigma_m,\pi^m\sigma_{m-1}/m\}.
\]
The chord radius of \(K_j^{(\ell)}\) is
\(2\sin(\delta_j^{(\ell)}/2)\le\delta_j^{(\ell)}\), so
\(K_j^{(\ell)}\subset\overline B_{\delta_j^{(\ell)}}(p_j^{(\ell)})\).

For each \(i<j\), let \(Q_{ij}^{(\ell)}\) be the full pair sphere
\(\{x\in\Sn^n:s_i^{(\ell)}(x)=s_j^{(\ell)}(x)\}\). Its radius is
\(1/|c_{ij}^{(\ell)}|\) by \eqref{eq:model}.
Use the strict pair tie representatives of the interfaces as in
the proof of Lemma~\ref{lem:capacity}. Explicitly,
\[
 \Sigma_{ij}^{(\ell)}
 =Q_{ij}^{(\ell)}\cap
   \{s_i^{(\ell)}<s_h^{(\ell)}\ \text{for all }h\notin\{i,j\}\}.
\]
Define \(\widehat\Sigma_{ij}^{(\ell)}\) by the same comparison with
\(h\in I\setminus\{i,j\}\) for \(i,j\in I\), and put
\(\widehat\Sigma_{ij}^{(\ell)}=\varnothing\) for the other pairs.
Off \(U_\ell\), all omitted labels lose to \(i_0\).
If \(i,j\in I\), this implies that the two comparisons agree there.
If either label is omitted, the original interface lies in \(U_\ell\).
Thus for every pair
\begin{align*}
 \Sigma_{ij}^{(\ell)}\triangle\widehat\Sigma_{ij}^{(\ell)}
   &\subset Q_{ij}^{(\ell)}\cap U_\ell,\\
 \big|\HH^m(\Sigma_{ij}^{(\ell)})-
             \HH^m(\widehat\Sigma_{ij}^{(\ell)})\big|
   &\le \sum_{h\notin I}\HH^m(Q_{ij}^{(\ell)}\cap K_h^{(\ell)})
    \le A_m\sum_{h\notin I}(\delta_h^{(\ell)})^m.
\end{align*}
Summing over pairs gives the explicit perimeter error
\[
 \big|P_s(v^{(\ell)})-P_{\Sn^n}(\widehat\Omega^{(\ell)})\big|
   \le \binom q2 A_m\sum_{h\notin I}(\delta_h^{(\ell)})^m
   \longrightarrow0 .
\]

\Step{Limits of the retained interfaces.}
Fix \(i<j\) in \(I\) and set
\[
 d_\ell=|\widehat c_{ij}^{(\ell)}|,\qquad
 u_\ell=\widehat c_{ij}^{(\ell)}/d_\ell,\qquad
 t_\ell=-\widehat\kappa_{ij}^{(\ell)}/d_\ell,\qquad
 R_\ell=\sqrt{1-t_\ell^2}=d_\ell^{-1}.
\]
They converge to \(d_\infty,u_\infty,t_\infty,R_\infty\), with
\(R_\infty>0\). For large \(\ell\) choose an orthogonal \(O_\ell\) sending \(u_\infty\)
to \(u_\ell\) and tending to \(\Id_{\R^D}\). One can rotate through
the angle between these vectors in their span and fix its orthogonal
complement, using the identity if they agree.
For \(\omega\in\Sn^n\cap u_\infty^\perp\) the map \(\Psi_\ell\)
parametrizes \(Q_{ij}^{(\ell)}\). Its tangent differential is
\(R_\ell O_\ell\), so the \(m\)-dimensional Jacobian is
\[
 \Psi_\ell(\omega)=t_\ell u_\ell+R_\ell O_\ell\omega,\qquad
 J_m\Psi_\ell=R_\ell^m .
\]
In particular,
\[
 \HH^m(\widehat\Sigma_{ij}^{(\ell)})
  =R_\ell^m\int_{\Sn^n\cap u_\infty^\perp}
    \prod_{h\in I\setminus\{i,j\}}
    \mathbf1_{\{\widehat s_h^{(\ell)}(\Psi_\ell(\omega))>
                 \widehat s_i^{(\ell)}(\Psi_\ell(\omega))\}}
    \,\dd\HH^m(\omega),
\]
where the empty product is \(1\). Define \(\Psi_\infty\) using the
limiting parameters and \(O_\infty=\Id_{\R^D}\).
For each \(h\in I\setminus\{i,j\}\), the vectors
\(\widehat c_{hi}^\infty\) and \(\widehat c_{ij}^\infty\) are
linearly independent. Indeed, they are images of independent coordinate
differences under \((\widehat C^\infty)^T|_{E_I}\), which is injective
by the Gram identity. Therefore the limiting third tie
\(\widehat s_h^\infty(\Psi_\infty(\omega))=
\widehat s_i^\infty(\Psi_\infty(\omega))\) is a proper affine
hyperplane section of the parameter sphere and has \(\HH^m\)-measure
zero. Outside the union of these sections, each indicator converges.
Since \(0<R_\ell\le1\) and the product is bounded by \(1\),
dominated convergence gives
\[
 \HH^m(\widehat\Sigma_{ij}^{(\ell)})
    \longrightarrow\HH^m(\widehat\Sigma_{ij}^\infty).
\]
On the extracted subsequence the perimeter error and the interface
limits yield
\[
 \lim_{\ell\to\infty}P_s(v^{(\ell)})
 =\sum_{\substack{i<j\\i,j\in I}}\HH^m(\widehat\Sigma_{ij}^\infty)
 =P_{\Sn^n}(\widehat\Omega^\infty).
\]
The right side equals \(P_{s,I}((v_i^\ast)_{i\in I})\), with the
empty sum when \(|I|=1\). Every subsequence has a further subsequence
with this limit. Define the boundary values as in \cite[\S1.4]{MNplateau}.
For any sequence \(v_j\to v^\ast\) in \(\overline{\mathcal V_q}\),
choose \(w_j\in\mathcal V_q\) with
\[
 |w_j-v_j|+|P_s(w_j)-P_s(v_j)|<1/j.
\]
Then \(w_j\to v^\ast\), so the interior limit at \(v^\ast\) gives
\(P_s(w_j)\to P_s(v^\ast)\) and the bound gives \(P_s(v_j)\to P_s(v^\ast)\).
\end{proof}

\begin{theorem}[Sharp moment inequality]\label{thm:moment}
Let \(n\ge2\), \(2\le q\le n+2\), and \(v\in\mathcal V_q\).
For every measurable \(q\)-partition \(\Omega\) of \(\Sn^n\) with
\(V(\Omega)=v\), one has
\begin{equation}\label{eq:moment}
 \tr\!\big(L_s(v)^{-1}N(\Omega)N(\Omega)^T\big)\le P_s(v).
\end{equation}
Equality holds if and only if \(\Omega\simeq_{\Sn^n} S(v)\).
\end{theorem}

\begin{proof}
If a symmetric \(H\) satisfies \(e_{ij}^THe_{ij}=0\) for all pairs,
the basis \(f_i=e_{iq}\), \(i<q\), gives
\[
 f_i^TH f_i=0,\qquad
 2f_i^THf_j=f_i^THf_i+f_j^THf_j-(f_i-f_j)^TH(f_i-f_j)=0 .
\]
Thus \(H=0\). Since every weight at \(G_s\) is positive,
\eqref{eq:gramhess} is strictly negative at \(G_s\) in every nonzero direction.
For \(G\ge0\), let \(G_t=(1-t)G_s+tG\). Its chord slopes satisfy
\[
 \widetilde h_v(G)-\widetilde h_v(G_s)
 \le \frac{\widetilde h_v(G_t)-\widetilde h_v(G_s)}{t}
 \le \tfrac12\tr(L_s(G-G_s)),\qquad 0<t<1 .
\]
For \(H=G-G_s\ne0\), the difference quotient equals
\(\tfrac12\tr(L_sH)+\tfrac t2D^2\widetilde h_v(G_s)[H,H]+o(t)\).
The Hessian term makes the last inequality strict for small \(t>0\).
At \(G_s\), \(\widetilde h_v(G_s)=\tr(C_s^TN_s)=P_s\) by
Lemma~\ref{lem:capacity} and \eqref{eq:model}. Thus the supporting-plane
gap satisfies
\[
 \delta_v(G):=\tfrac12\big(P_s+\tr(L_sG)\big)-\widetilde h_v(G)\ge0,
 \qquad \delta_v(G)=0\ \Longleftrightarrow\ G=G_s .
\]
Take \(N=N(\Omega)\), \(C=L_s^{-1}N\), \(G=CC^T\), and
\(M=\tr(L_s^{-1}NN^T)\). Both \(\tr(C^TN)\) and \(\tr(L_sG)\)
equal \(M\). The deficit splits as
\begin{equation}\label{eq:moment-decomposition}
 P_s-M=2\delta_v(G)+2\big(h_v(C)-\tr(C^TN)\big).
\end{equation}
The second term is nonnegative by \eqref{eq:h}. Equality requires
\(G=G_s>0\) and that
\(\Omega\) maximizes \(h_v(C)\). Since \(C\) and \(C_s\) have the same
Gram matrix, an orthogonal transformation matches their rows.
Lemma~\ref{lem:capacity} then matches the partitions up to null sets.
Conversely, \(N_s=L_sC_s\) gives \(\tr(L_s^{-1}N_sN_s^T)=P_s\), and
orthogonal transformations leave the equality invariant.
\end{proof}

\section{Spherical perimeter comparison}\label{sec:sphere}

\subsection{A differential inequality on the Möbius orbit}

\begin{definition}[Orbit deficit]\label{def:orbit}
Use coordinates \(y'\in\R^D\), \(y_0\in\R\) in the
ambient Lorentz space. The hyperboloid and its origin are
\[
  \Hy^{n+1}=\{y=(y',y_0):\langle y,y\rangle_L=-1,\ y_0>0\},
 \qquad o=(0,1).
\]
The induced metric and radial coordinates away from \(o\) are
\begin{align*}
 r&=\dist_{\Hy}(o,y),\qquad y=(\sinh r\,\theta,\cosh r),
                      \quad \theta\in\Sn^n,\\
 g_{\Hy}&=\dd r^2+\sinh^2 r\,g_{\Sn^n}.
\end{align*}
The metric \(g_{\Sn^n}\) is the unit round metric.
Assume \(2\le q\le n+2\) and let \(\Omega\in\mathcal C_q(\Sn^n)\)
have \(V(\Omega)\in\mathcal V_q\). For \(x\in\Sn^n\) and \(y\in\Hy^{n+1}\),
\(y_0-y'\cdot x\ge y_0-|y'|=(y_0+|y'|)^{-1}>0\). Write \(V(y)=(V_i(y))_i\)
and put
\begin{align*}
 u_x(y)&=-\langle Z(x),y\rangle_L=y_0-y'\cdot x,\qquad
 \lambda_y(x)=u_x(y)^{-1},\\
 V_i(y)&=\int_{\Omega_i}\lambda_y^n\,\dd\HH^n,\qquad
 P(y)=\sum_{i<j}\int_{\Sigma_{ij}}\lambda_y^m\,\dd\HH^m,\\
 J(y)&=P(y)-P_s(V(y)),\qquad J^-(y)=\max\{-J(y),0\}.
\end{align*}
When several clusters occur, write \(V_i^\Omega\) to show which
cluster defines the integral. In polar coordinates \(J(r,\theta)\),
\(u_x(r,\theta)\) and \(\lambda_{r,\theta}(x)\) mean evaluation
at \(y=(\sinh r\,\theta,\cosh r)\).
\end{definition}

The radial metric in Definition~\ref{def:orbit} follows by taking the
Lorentz square of
\(\dd y=(\cosh r\,\theta\,\dd r+\sinh r\,\dd\theta,\sinh r\,\dd r)\),
using \(\theta\cdot\dd\theta=0\). For \(y=(y',y_0)\), put
\begin{equation}\label{eq:orbit-boost}
 g_y=
 \begin{pmatrix}
  \Id_{\R^D}+\dfrac{y'y'^T}{1+y_0}&-y'\\
  -y'^T&y_0
 \end{pmatrix}.
\end{equation}
The identity \(y_0^2-|y'|^2=1\) gives \(g_y\in O^+(D,1)\) and \(g_yy=o\).
Indeed the spatial block \(A\) satisfies \(Ay'=y_0y'\) and
\(A^2=\Id_{\R^D}+y'y'^T\), and the time coordinate of \(g_yZ(x)\)
is \(y_0-y'\cdot x>0\).
For any \(g\in O^+(D,1)\) with \(gy=o\),
\(\alpha_g(x)=-\langle gZ(x),o\rangle_L=u_x(y)\).
The conformal length factor in Definition~\ref{def:lorentz} gives
\[
 V(y)=V(\Omega^y)\in\mathcal V_q,\qquad P(y)=P_{\Sn^n}(\Omega^y),
 \qquad \Omega^y=\varphi_g(\Omega).
\] Two such choices of \(g\) differ
by a spatial orthogonal map acting on \(\Omega^y\).

\begin{proposition}[Orbit comparison]\label{prop:orbit}
Let \(\Omega\) be as in Definition~\ref{def:orbit} and
\(2\le q\le n+2\). With \(\Delta=\diver\nabla\) on \(\Hy^{n+1}\),
all \(V_i\) and \(P\) are smooth, \(\Delta V_i=0\),
\((\Delta+m)P=0\), and
\begin{equation}\label{eq:orbit}
 (\Delta+m)J
 =m\big(\tr(L_s(V(y))^{-1}N(\Omega^y)N(\Omega^y)^T)-P_s(V(y))\big)
 \le0 .
\end{equation}
\end{proposition}

\begin{proof}
Fix \(x\in\Sn^n\). Write \(X\in T_y\Hy^{n+1}\) for a tangent
direction and \({}^\top\) for Lorentz-orthogonal projection
to that tangent space. Projecting \(-Z(x)\) yields
\(\nabla u_x=-Z(x)+u_x y\). Using \(\langle Z,Z\rangle_L=0\),
\(\langle Z,y\rangle_L=-u_x\), and \(\langle y,y\rangle_L=-1\), we get
\[
 |\nabla u_x|^2=2u_x^2-u_x^2=u_x^2,\qquad
 \nabla_X\nabla u_x=(X(u_x)y+u_x X)^{\top}=u_x X .
\]
The hyperboloid has dimension \(n+1\). For any real exponent
\(\alpha\), the chain rule gives
\begin{align*}
 \Delta u_x^{-\alpha}
 &=-\alpha u_x^{-\alpha-1}(n+1)u_x+
                \alpha(\alpha+1)u_x^{-\alpha-2}u_x^2\\
 &=-\alpha(n-\alpha)u_x^{-\alpha}.
\end{align*}
On compact subsets of the hyperboloid, \(u_x\) is uniformly bounded
below for \(x\in\Sn^n\). Differentiation under the finite volume and
area integrals is justified there. Taking \(\alpha=n,m\) gives the
asserted equations for \(V_i,P\).

At \(o\), for a spatial tangent vector \(a\in\R^D\), differentiation
gives \(D V_i(o)[a]=n\int_{\Omega_i}a\cdot x\,\dd\HH^n=-N_i\cdot a\).
Fix \(y_*\) and take \(g y_*=o\). Lorentz invariance gives
\[
 u_x(y)=-\langle gZ(x),gy\rangle_L
       =\lambda_{y_*}(x)^{-1}u_{\varphi_g(x)}(gy),\qquad
 V_i^\Omega(y)=V_i^{\varphi_g(\Omega)}(gy).
\]
The volume identity uses the Jacobian \(\lambda_{y_*}^n\).
With \(g\) fixed and \((X_\alpha)_{\alpha=1}^{n+1}\) an orthonormal frame,
differentiation and the chain rule give
\begin{align*}
 DV^\Omega(y_*)&=-N(\Omega^{y_*})Dg(y_*),\\
 DV^\Omega(y_*)DV^\Omega(y_*)^T&=N(\Omega^{y_*})N(\Omega^{y_*})^T,\\
 \Delta(P_s\circ V)&=\sum_{\alpha=1}^{n+1}
       D_v^2P_s(V)[DV(X_\alpha),DV(X_\alpha)]
       +D_vP_s(V)[\Delta V].
\end{align*}
Here \(Dg(y_*)\) is an isometry and \(DV\) takes values in \(E\)
since \(\sum_iV_i=\sigma_n\). Using \(\Delta V=0\) then gives
\begin{align*}
 \Delta(P_s\circ V)
 &=\tr\big(D_v^2P_s(V)\,DV\,DV^T\big)
   =-m\,\tr\big(L_s(V)^{-1}N(\Omega^y)N(\Omega^y)^T\big),\\
 (\Delta+m)J&=-\Delta(P_s\circ V)-mP_s\circ V .
\end{align*}
The last expression is nonpositive by Theorem~\ref{thm:moment}.
\end{proof}

\subsection{The negative deficit and decay at infinity}

\begin{lemma}[Merging a cell]\label{lem:merge}
Let \(3\le q\le n+2\) and suppose that the spherical perimeter
comparison \(P_{\Sn^n}(\Theta)\ge P_s(V(\Theta))\) holds for
every spherical cluster \(\Theta\) with \(q-1\) positive-volume labels.
Then for every spherical \(q\)-cluster with all volumes positive
and every \(y\in\Hy^{n+1}\),
\begin{equation}\label{eq:merge}
 J^-(y)\le C_n\min_i V_i(y)^{m/n}.
\end{equation}
\end{lemma}

\begin{proof}
At an orbit point set \(v=V(y)\) and let \(\Theta\) merge cell \(i\)
into \(j\ne i\). By the boundary identity in Lemma~\ref{lem:standard},
the induction hypothesis, and \eqref{eq:modelhess},
\begin{align*}
 I&=\{1,\ldots,q\}\setminus\{i\},\qquad v(t)=v+(t-v_i)e_{ij},
       &&0\le t\le v_i,\\
 P_s(v(0))&=P_{s,I}((v_k(0))_{k\in I})
    \le P_{\Sn^n}(\Theta)=P(y)-\HH^m(\Sigma_{ij}(\Omega^y)),\\
 \frac{\mathrm d}{\mathrm dt}P_s(v(t))
    &=m(\kappa_i(v(t))-\kappa_j(v(t)))
      \le m\left(\frac{\sigma_{n-1}}n\right)^{1/n}t^{-1/n},
      &&0<t\le v_i .
\end{align*}
The derivative bound follows from \eqref{eq:cap} for a positive
curvature difference. Integrate from \(a\) to \(v_i\) and take
\(a\downarrow0\) by continuity of \(P_s\).
\[
 P_s(v)-P(y)\le P_s(v)-P_s(v(0))
            \le C_n\int_0^{v_i}t^{-1/n}\,\dd t
            \le C'_n v_i^{m/n}.
\]
Take the positive part and then the minimum over \(i\).
\end{proof}

\begin{lemma}[Volume near all closed cells]\label{lem:tube}
Let \(\Omega\) be a perimeter minimizer on \(\Sn^n\) at positive
volumes, with \(q\ge3\). Take the open representatives of
\cite[Theorem~2.4(i)--(ii)]{MNstructure}, and put
\[
 K_i=\overline{\Omega_i},\qquad
 \mu_\Sigma=\sum_{i<j}\HH^m\!\lfloor\Sigma_{ij},\qquad
 \rho(\theta)=\max_i\dist_{\Sn^n}(\theta,K_i),\qquad
 F(s)=\HH^n\{\rho\le s\}.
\]
There are \(C,s_0>0\) depending on \(\Omega\) such that for
\(0<s<s_0\),
\begin{equation}\label{eq:tube}
 F(s)\le C s\,\mu_\Sigma\{\rho\le3s\}=o(s)\qquad(s\downarrow0).
\end{equation}
\end{lemma}

\begin{proof}
\Step{General regularity and first variation.}
By \eqref{eq:perimeter} and \cite[Theorem~2.4(i)]{MNstructure},
\[
 S_\Sigma:=\operatorname{supp}\mu_\Sigma
 =\bigcup_i\overline{\partial^*\Omega_i}
 =\bigcup_i\partial\Omega_i .
\]
Part (ii), due to Almgren \cite{Almgren}, gives a smooth two-phase
neighborhood at every point of each reduced interface. Let
\(\mathcal W\) be the integral \(m\)-varifold of multiplicity one on the
union of the interfaces, with mass measure \(\mu_\Sigma\) and
approximate tangent plane \(T_x\Sigma=T_x\Sigma_{ij}\) on \(\Sigma_{ij}\).
For a smooth sphere-tangent field \(Y\), let \(\delta P(Y)\), \(\delta V(Y)\)
be the first variations and \(Y^\top\) the projection to \(T_x\Sigma\).
Use the unweighted case of \cite[Lemmas~2.11 and~2.14]{MNstructure}.
For the present minimizer,
\[
 H_{ij}:=\diver_{\Sigma_{ij}}\nu_{ij}=\Lambda_i-\Lambda_j
 \quad(\Sigma_{ij}\ne\varnothing),\qquad \Lambda\in E.
\]
The first variation identities (2.9)--(2.10) in that reference give
\begin{align*}
 \sum_{i<j}\int_{\Sigma_{ij}}\diver_{\Sigma_{ij}}Y^\top\,\dd\HH^m&=0,\\
 \delta V(Y)&=\sum_{i<j}e_{ij}\int_{\Sigma_{ij}}Y\cdot\nu_{ij}\,\dd\HH^m,\\
 \delta P(Y)&=\Lambda\cdot\delta V(Y)
     =\sum_{i<j}(\Lambda_i-\Lambda_j)
               \int_{\Sigma_{ij}}Y\cdot\nu_{ij}\,\dd\HH^m .
\end{align*}

\Step{A uniform lower density bound.}
For \(X\in C_c^\infty(\R^D;\R^D)\), let \(X_T\)
be the tangent projection of its restriction to \(\Sn^n\). For \(X=X_T+(X\cdot x)x\) and a
unit tangent vector \(\tau\in T_x\Sigma\),
\[
 \langle D_\tau((X\cdot x)x),\tau\rangle=X\cdot x,\qquad
 \diver_{T_x\Sigma}X=\diver_{T_x\Sigma}X_T+m(X\cdot x).
\]
Integrate against \(\mu_\Sigma\) and use the first variation
formula for \(X_T\). The generalized mean curvature vector
\(H_{\mathcal W}\) in \(\R^D\) satisfies
\begin{align*}
 \delta_{\R^D}\mathcal W(X)&=-\int H_{\mathcal W}\cdot X\,\dd\mu_\Sigma,\\
 H_{\mathcal W}(x)&=-H_{ij}\nu_{ij}(x)-mx \quad(x\in\Sigma_{ij}),\\
 \|H_{\mathcal W}\|_{L^\infty(\mu_\Sigma)}
   &\le M:=m+\max_{i,j}|\Lambda_i-\Lambda_j| .
\end{align*}
For an integral \(m\)-varifold in \(\R^D\) with locally finite mass
measure \(\mu_\Sigma\) and generalized mean curvature bounded in norm
by \(M\), Allard's monotonicity formula \cite[\S5]{Allard} gives that
\(R\mapsto e^{MR}R^{-m}\mu_\Sigma(B_R^{\R^D}(x_0))\) is
nondecreasing for every \(x_0\) and \(R>0\).
At each smooth two-phase point \(z\),
\(\lim_{R\downarrow0}R^{-m}\mu_\Sigma(B_R^{\R^D}(z))=\omega_m\)
by multiplicity one.
Such points are dense in \(\operatorname{supp}\mu_\Sigma\).
For a support point \(x_0\) choose \(z\) within Euclidean distance
\(s/4\) of \(x_0\), and apply monotonicity to \(B_{s/4}^{\R^D}(z)\).
For sufficiently small \(s\) this ball, intersected with \(\Sn^n\),
lies in \(B_s^{\Sn^n}(x_0)\), by the chord formula \(2\sin(s/2)\).
We obtain constants \(c,s_0>0\) depending on \(\Omega\) and \(n\) such that
\[
 \mu_\Sigma(B_s^{\Sn^n}(x_0))
 \ge \mu_\Sigma(B_{s/4}^{\R^D}(z))
 \ge e^{-Ms/4}\omega_m(s/4)^m\ge c\,s^m
 \qquad (0<s<s_0).
\]
\Step{From lower density to the tube estimate.}
The function \(\rho\) is \(1\)-Lipschitz. A smooth two-phase point
is at positive distance from every other closed cell, so \(q\ge3\)
gives \(\mu_\Sigma\{\rho=0\}=0\). The closed cells cover \(\Sn^n\).
Since \(K_j\subset\Sn^n\setminus\Omega_i\) for \(j\ne i\),
a shortest path into \(K_j\) meets \(\partial\Omega_i\).
A point outside the open cells already belongs to \(S_\Sigma\). Thus
\[
 \begin{gathered}
 \theta\in\Omega_i,\quad j\ne i
 \ \Longrightarrow\
 \dist(\theta,S_\Sigma)\le\dist(\theta,\partial\Omega_i)
                          \le\dist(\theta,K_j),\\
 \rho(\theta)\le s
 \ \Longrightarrow\
 \exists x\in S_\Sigma:\ \dist(\theta,x)\le s,\quad \rho(x)\le2s .
 \end{gathered}
\]
Let \(x_1,\ldots,x_{N_s}\in S_\Sigma\cap\{\rho\le2s\}\)
be the centers of a maximal disjoint family of open \(s\)-balls.
Maximality and the distance bounds give
\[
 \{\rho\le s\}\subset\bigcup_{a=1}^{N_s}\overline B_{3s}(x_a),
 \qquad
 \bigcup_{a=1}^{N_s}B_s(x_a)\subset\{\rho\le3s\}.
\]
Use the lower density bound in the disjoint balls and the volume upper bound in the enlarged balls.
\[
 N_s c\,s^m\le\mu_\Sigma\{\rho\le3s\},\qquad
 F(s)\le C_n N_s s^n\le C\,s^{n-m}\mu_\Sigma\{\rho\le3s\}.
\]
Use \(n-m=1\) and continuity from above of the finite measure
\(\mu_\Sigma\) to obtain \eqref{eq:tube}.
\end{proof}

\begin{lemma}[Angular decay]\label{lem:decay}
Let \(3\le q\le n+2\) and let \(\Omega\) be a spherical minimizer
with positive cell volumes. Assume the perimeter comparison for \(q-1\)
labels in Lemma~\ref{lem:merge} and use the open representatives
and \(\rho\) of Lemma~\ref{lem:tube}. Put
\(\overline{J^-}(r)=\sigma_n^{-1}\int_{\Sn^n}J^-(r,\theta)\,\dd\HH^n(\theta)\).
Then
\begin{equation}\label{eq:w-decay}
 \overline{J^-}(r)=
 \begin{cases}
 o(e^{-r}),&n>2,\\
 o(r e^{-r}),&n=2
 \end{cases}
 \qquad(r\to\infty).
\end{equation}
\end{lemma}

\begin{proof}
Write \(\epsilon=e^{-r}\) and \(\gamma=\dist_{\Sn^n}(\theta,x)\).
For \(r\ge1\),
\[
 u_x(r,\theta)=\epsilon+\sinh r(1-\cos\gamma)
      \ge c\big(\epsilon+\epsilon^{-1}\gamma^2\big),\qquad
 \lambda_{r,\theta}(x)\le C\frac{\epsilon}{\epsilon^2+\gamma^2}.
\]
Choose a label \(i\) with \(\dist(\theta,K_i)=\rho(\theta)\).
Its cell is disjoint from \(B_{\rho(\theta)}(\theta)\), so for \(\rho>0\),
\[
 V_i(r,\theta)\le C_n\epsilon^n\int_\rho^\pi
               \gamma^{-2n}\sin^{n-1}\gamma\,\dd\gamma
      \le C_n\epsilon^n\int_\rho^\pi\gamma^{-n-1}\,\dd\gamma
      \le C'_n(\epsilon/\rho)^n .
\]
We also have \(V_i\le\sigma_n\). Together with \eqref{eq:merge} this gives
\(J^-(r,\theta)\le C_n\min\{1,(\epsilon/\rho(\theta))^m\}\), with the right
side interpreted as \(C_n\) at \(\rho=0\).
Fix \(R_0>\max \rho\). For \(0<\epsilon<R_0\) the layer formula is
\[
 \min\{1,(\epsilon/\rho)^m\}
   =(\epsilon/R_0)^m
    +m\epsilon^m\int_\epsilon^{R_0}
                \mathbf1_{\{\rho\le s\}}\,s^{-m-1}\,\dd s .
\]
Integrating over the angular variable yields
\[
 \overline{J^-}(r)\le C\left(\epsilon^m+
           m\epsilon^m\int_\epsilon^{R_0}F(s)s^{-m-1}\,\dd s\right).
\]
By Lemma~\ref{lem:tube}, for every \(\delta>0\) there is
\(s_\delta>0\) with \(F(s)\le\delta s\) for \(0<s\le s_\delta\).
For \(\epsilon<s_\delta\) the part \(s\ge s_\delta\) is
\(O_\delta(\epsilon^m)\). On the remaining interval,
\[
 \epsilon^m\int_\epsilon^{s_\delta} F(s)s^{-m-1}\,\dd s
 \le
 \begin{cases}
   \delta\epsilon/(m-1),&m>1,\\
   \delta\epsilon\log(s_\delta/\epsilon),&m=1 .
 \end{cases}
\]
Divide by \(\epsilon\) for \(m>1\) or by
\(\epsilon\log(1/\epsilon)\) for \(m=1\). Take \(\epsilon\downarrow0\)
and then \(\delta\downarrow0\).
\end{proof}

\subsection{Radial comparison and equality}

\begin{lemma}[Positive radial solutions]\label{lem:radial}
For \(n\ge2\), \(r\ge0\), and any fixed \(\theta\in\Sn^n\), let
\[
 h_n(r)=\frac1{\sigma_n}\int_{\Sn^n}
            (\cosh r-\sinh r\,\theta\cdot x)^{-1}\,\dd\HH^n(x).
\]
Then \(h_n>0\), \((\Delta+m)h_n=0\), \(h_n(0)=1\), \(h_n'(0)=0\), and
\[
 h_2(r)=\frac r{\sinh r}\quad(r>0),\qquad
 \lim_{r\to\infty}e^r h_n(r)=\frac{2(n-1)}{n-2}\quad(n>2).
\]
On \(r>0\) the function \(b_n(r)=(\sinh r)^{-m}\) also satisfies
\((\Delta+m)b_n=0\). As \(r\to\infty\) one has
\[
 b_n(r)\sim 2^m e^{-mr},\qquad \frac{b_n(r)}{h_n(r)}\longrightarrow0 .
\]
\end{lemma}

\begin{proof}
The integral is radial by orthogonal invariance, and the equation
follows from the kernel calculation in Proposition~\ref{prop:orbit}
with exponent \(1\). At \(r=0\) we get
\[
 h_n(0)=1,\qquad
 h_n'(0)=\frac1{\sigma_n}\int_{\Sn^n}\theta\cdot x\,\dd\HH^n(x)=0 .
\]
For \(x\) uniform on \(\Sn^n\), the density of \(t=\theta\cdot x\) is
\((\sigma_{n-1}/\sigma_n)(1-t^2)^{(n-2)/2}\) on \((-1,1)\).
For \(n=2\) it is \(1/2\), giving for \(r>0\)
\[
 h_2(r)=\frac1{2\sinh r}\log\frac{\cosh r+\sinh r}{\cosh r-\sinh r}
       =\frac r{\sinh r}.
\]
For \(n>2\), \(\epsilon=e^{-r}\) gives
\(e^r/u_x=2/(1-t+\epsilon^2(1+t))\le2/(1-t)\).
The latter is integrable under the law of \(t\) for \(n>2\).
Writing \(z=(1-t)/2\), the density is proportional to
\(z^{n/2-1}(1-z)^{n/2-1}\). Dominated convergence gives
\[
 \lim_{r\to\infty} e^r h_n(r)
 =\frac{B(n/2-1,n/2)}{B(n/2,n/2)}
 =\frac{n-1}{n/2-1}=\frac{2(n-1)}{n-2},
\]
where \(B(a,b)=\int_0^1 z^{a-1}(1-z)^{b-1}\,\dd z\).
For \(a=n/2>1\) the ratio follows from
\(B(a,a)=(a-1)B(a-1,a)/(2a-1)\).

For radial functions the metric in Definition~\ref{def:orbit}
gives \(\Delta f=f''+n\coth r\,f'\) on \(r>0\). Consequently
\[
 \frac{b_n'}{b_n}=-m\coth r,\qquad
 \frac{(\Delta+m)b_n}{b_n}
   =\frac{m}{\sinh^2 r}-m\coth^2 r+m=0 .
\]
The asymptotic for \(b_n\) follows from \(\sinh r\sim e^r/2\).
The ratio is \(1/r\) for \(n=2\) and tends to zero for \(n>2\)
by the limit for \(h_n\).
\end{proof}

For a smooth function \(f\) on the hyperboloid, the product rule
and \((\Delta+m)h_n=0\) give
\begin{equation}\label{eq:ground-state}
 h_n(\Delta+m)(h_nf)=\diver(h_n^2\nabla f).
\end{equation}

\begin{proof}[Proof of Theorem~\ref{thm:main} on the sphere]
\Step{Induction on the number of labels.}
For \(q=2\) the model cell is a cap and
\(P_{\Sn^n}(\Omega)=\Per_{\Sn^n}(\Omega_1)\).
The spherical isoperimetric theorem \cite[(2.2)]{BDF} states that if
\(n\ge2\), \(A\subset\Sn^n\) has finite perimeter, and \(B\) is a
geodesic ball with \(0<|B|_{\Sn^n}=|A|_{\Sn^n}<\sigma_n\), then
\[
 \Per_{\Sn^n}(A)\ge\Per_{\Sn^n}(B).
\]
Equality holds exactly when \(A\) agrees with a geodesic ball up to a null set.
Taking \(A=\Omega_1\) gives the base comparison and its equality case.
Fix \(q\ge3\) and assume the spherical comparison
for \(q-1\) labels. If a violating competitor exists at some \(v\in\mathcal V_q\),
take a minimizer at \(v\) by the probability-measure case of
\cite[Theorem~2.3(i)]{MNstructure} applied as in Section~\ref{sec:foundations}.
This minimizer satisfies \(J(o)<0\). By \eqref{eq:orbit} and
\eqref{eq:ground-state}, \(u=-J/h_n\) satisfies
\(\diver(h_n^2\nabla u)\ge0\).
Let \(\chi_\varepsilon\) be the convolution of \(t_+\) with a
smooth probability mollifier supported in \((0,\varepsilon)\).
It is convex and nondecreasing, and
\(|\chi_\varepsilon(t)-t_+|\le\varepsilon\). The chain rule gives
\[
 \diver\big(h_n^2\nabla\chi_\varepsilon(u)\big)
 =\chi_\varepsilon'(u)\diver(h_n^2\nabla u)
   +h_n^2\chi_\varepsilon''(u)|\nabla u|^2\ge0 .
\]
The locally uniform limit is \(u_+=J^-/h_n\), so
\(\diver(h_n^2\nabla u_+)\ge0\) in distributions.
Let \(f(r)=\overline{J^-}(r)/h_n(r)\), the angular mean of \(u_+\).
Using \(u_+\) locally Lipschitz, test this inequality with a
nonnegative radial test \(\psi\in C_c^\infty((0,\infty))\) and
integrate over directions with volume element
\((\sinh r)^n\,\dd r\,\dd\HH^n(\theta)\). After division by \(\sigma_n\),
\begin{equation}\label{eq:radial-flux}
 -\int_0^\infty (\sinh r)^n h_n(r)^2 f'(r)\psi'(r)\,\dd r\ge0 .
\end{equation}
Near \(o\), \(J<0\), so \(f\) is smooth and \(f'\) is bounded as
\(r\downarrow0\). Thus \eqref{eq:radial-flux} gives
\[
 a(r)=(\sinh r)^n h_n(r)^2,\qquad
 (af')'\ge0\ \ (\mathcal D'(0,\infty)),\qquad
 \lim_{r\downarrow0}a(r)f'(r)=0 .
\]
Here \(\mathcal D'\) denotes distributions. The nondecreasing
representative of \(af'\) is nonnegative.
Since \(a(r)>0\) for \(r>0\) and \(f\) is locally Lipschitz,
\(f(r)\ge f(0)=J^-(o)>0\). This contradicts \(f(r)\to0\), which
follows from Lemmas~\ref{lem:decay} and \ref{lem:radial}.

\Step{Spherical equality for \(q\ge3\).}
If a cluster has \(P_{\Sn^n}(\Omega)=P_s(V(\Omega))\), the
global comparison applies at every orbit point. Thus \(J\ge0\),
\(J(o)=0\), and \eqref{eq:orbit} implies \(\Delta J\le -mJ\le0\).
The strong minimum principle gives \(J\equiv0\).
In particular \eqref{eq:orbit} at \(o\) forces equality in
\eqref{eq:moment}. By Theorem~\ref{thm:moment},
\(\Omega\simeq_{\Sn^n} S(V(\Omega))\). This proves
Theorem~\ref{thm:main} on the sphere.
\end{proof}

\section{Euclidean optimality and rigidity}\label{sec:euclidean}

\subsection{The profile at zero curvature}

\begin{definition}[Space-form profile]\label{def:spaceform}
For \(K\in\R\), let \(X_K\) be the complete simply connected
\(n\)-dimensional space form of sectional curvature \(K\).
Fix an integer \(k\ge1\). A vector \(u\in(0,\infty)^k\)
is admissible when \(\sum_i u_i<|X_K|_{X_K}\). For such \(u\), set
\[
 I_K(u)=\inf\{P_{X_K}(\Omega):\
     \Omega\in\mathcal C_{k+1}(X_K),\ |\Omega_i|_{X_K}=u_i
                                   \ (1\le i\le k)\}.
\]
The exterior is \(\Omega_{k+1}=X_K\setminus\bigcup_{i=1}^k\Omega_i\)
up to null sets. Its volume is \(|X_K|_{X_K}-\sum_i u_i\), which
is infinite for \(K\le0\). For \(q=k+1\), \(I_0=I_{\R^n}\).
\end{definition}

\begin{lemma}[Exact-volume flat limit]\label{lem:flat}
Fix \(n\ge2\) and a finite integer \(k\ge1\).
Let \(K_j\to0\) and \(u^{(j)}\to u\in(0,\infty)^k\), with each \(u^{(j)}\)
admissible for \(X_{K_j}\). Then
\[
 \lim_{j\to\infty} I_{K_j}(u^{(j)})=I_0(u).
\]
\end{lemma}

\begin{proof}
\Step{Continuity at \(K=0\).}
Use the bounded finite chambers furnished by
\cite[Theorems~2.3(ii) and~2.4(i)]{MNstructure}, with the Euclidean
hypotheses verified in Section~\ref{sec:foundations}.
For nearby \(u,\widetilde u>0\), shrink a bounded minimizer at \(u\) by
\(\alpha=\min\{1,\min_i(\widetilde u_i/u_i)^{1/n}\}\).
For each \(i\) with \(\widetilde u_i>\alpha^n u_i\), assign a ball
of volume \(\widetilde u_i-\alpha^n u_i\) from the exterior to label \(i\).
Choose the balls so that their closures are mutually disjoint and disjoint
from the closures of the finite chambers. A ball of volume \(b>0\) has perimeter
\(\gamma_n b^{m/n}\), where \(\gamma_n=n\omega_n^{1/n}\). Thus
\[
 I_0(\widetilde u)\le \alpha^m I_0(u)
                   +\gamma_n\sum_i(\widetilde u_i-\alpha^n u_i)^{m/n}.
\]
As \(\widetilde u\to u\), \(\alpha\to1\) and the sum tends to zero.
With \(u,\widetilde u\) interchanged the inequality has the form
\(I_0(u)\le\widetilde\alpha^m I_0(\widetilde u)+o(1)\), where
\(\widetilde\alpha\to1\) and \(\widetilde\alpha>0\). Dividing by
\(\widetilde\alpha^m\) gives the matching lower limit.

\Step{Cutting into bounded pieces.}
Let \(K\ne0\), and let \(\Omega\) be a cluster in \(X_K\) with prescribed
finite volumes \(u\). Put \(U=\bigcup_{i\le k}\Omega_i\),
\(W=|U|_{X_K}\). Choose \(R>0\) with \(|K|R^2\le a_n\) for a sufficiently
small dimensional constant \(a_n\). For \(K>0\) this guarantees
\(3R\) is below the injectivity radius.
Take a maximal collection \(\{p_j\}_j\) with
\(\dist_{X_K}(p_i,p_j)\ge R\) for \(i\ne j\). We may choose
\(a_n\) small enough that maximality and the polar radius below give
\begin{align*}
 X_K&=\bigcup_j B_R(p_j),&
 B_{R/2}(p_i)\cap B_{R/2}(p_j)&=\varnothing\quad(i\ne j),\\
 c_n s^n&\le |B_s(p)|_{X_K}
   =\sigma_{n-1}\int_0^s\operatorname{sn}_K(t)^{n-1}\,\dd t
   \le C_n s^n && (0<s\le3R).
\end{align*}
The volume estimate uses \(t/2\le\operatorname{sn}_K(t)\le2t\).
The disjoint \(R/2\)-balls with \(p\in B_{2R}(p_j)\) lie in
\(B_{5R/2}(p)\). Thus
\[
 \sum_j \mathbf1_{B_{2R}(p_j)}(p)
 \le \frac{C_n(5R/2)^n}{c_n(R/2)^n}\le C'_n .
\]
The net is locally finite by the disjoint-ball estimate on compact sets, hence countable.
For each \(j\), coarea gives
\[
 \int_R^{2R}\HH_{X_K}^{m}(U\cap\partial B_s(p_j))\,\dd s
      =|U\cap(B_{2R}(p_j)\setminus B_R(p_j))|_{X_K}.
\]
For a locally finite-perimeter set \(A\), use the distance function \(d(x)=\dist(x,p)\)
on an annulus with \(R<d<2R\). On this annulus \(d\) is smooth and
\(|\nabla d|=1\). For almost every radius \(r\) in the annulus
\(|D\mathbf1_A|(\partial B_r(p))=0\). For \(B=B_r(p)\) and
\(\nu_B=\nabla d|_{\partial B}\), the restriction identities are
\begin{equation}\label{eq:good-cut}
 \begin{aligned}
 D\mathbf1_{A\cap B}
   &=(D\mathbf1_A)\lfloor B
      -\mathbf1_A\nu_B\,\HH_{X_K}^m\lfloor\partial B,\\
 D\mathbf1_{A\setminus B}
   &=(D\mathbf1_A)\lfloor (X_K\setminus\overline B)
      +\mathbf1_A\nu_B\,\HH_{X_K}^m\lfloor\partial B .
 \end{aligned}
\end{equation}
These are the intersection and difference formulas of
\cite[\S16.1]{Maggi} in normal coordinates.
For almost every radius the slice of \(\mathbf1_A\) agrees
\(\HH_{X_K}^{m}\)-almost everywhere with its value on the
density-one representative of \(A\), by coarea.

For a remaining cluster \(A=(A_i)_i\), let \(A^{\mathrm{in}}\) and
\(A^{\mathrm{out}}\) have finite labels \(A_i\cap B\) and \(A_i\setminus B\),
respectively, and exteriors given by their complements. On a good
cut the trace label is unique almost everywhere by coarea.
On \(\partial B\), each finite trace contributes one interface
to each piece by \eqref{eq:good-cut} and the factor \(1/2\) in
\eqref{eq:perimeter}. Off the sphere the old perimeter is split
among the pieces. Hence
\[
 P_{X_K}(A^{\mathrm{in}})+P_{X_K}(A^{\mathrm{out}})
 =P_{X_K}(A)+2\int_{\partial B}\sum_{i=1}^k\mathbf1_{A_i}\,\dd\HH^m_{X_K}.
\]
Choose \(r_j\in(R,2R)\) successively such that \eqref{eq:good-cut}
holds for the remaining cluster and
\[
 \HH^m_{X_K}(U\cap\partial B_{r_j}(p_j))
 \le \frac2R\,|U\cap(B_{2R}(p_j)\setminus B_R(p_j))|_{X_K}.
\]
By coarea the displayed bound holds on at least half the interval,
also when the annular volume is zero. The trace of the remaining
finite cells is bounded by that of \(U\) for almost every radius.
Consequently, if \(Q_j\) is the \(j\)-th piece cluster and \(R_l\)
the remainder after \(l\) cuts,
\begin{align*}
 \sum_{j\le l}P_{X_K}(Q_j)+P_{X_K}(R_l)
 &\le P_{X_K}(\Omega)
       +2\sum_{j\le l}\HH_{X_K}^{m}(U\cap\partial B_{r_j}(p_j))\\
 &\le P_{X_K}(\Omega)
       +\frac4R\sum_{j\le l}|U\cap(B_{2R}(p_j)\setminus B_R(p_j))|_{X_K}\\
 &\le P_{X_K}(\Omega)+C_n W/R .
\end{align*}
Dropping the nonnegative remaining perimeter and letting
\(l\to\infty\) bounds the sum of all piece perimeters.
Every finite label has the original total volume by the covering.

\Step{An exact Jacobian and the lower limit.}
In geodesic polar coordinates about \(p_j\), \(r\) is distance to
\(p_j\) and \(\theta\) belongs to the unit sphere in \(T_{p_j}X_K\).
Write \(g_{\Sn^{n-1}}\) for its round metric. The polar metric
\(g_K\) and the volume-preserving Euclidean radius \(f_K\) are
\begin{align*}
 g_K&=\dd r^2+\operatorname{sn}_K(r)^2g_{\Sn^{n-1}},&
 \operatorname{sn}_K(r)&=
 \begin{cases}
   \sin(\sqrt K r)/\sqrt K,& K>0,\\
   r,& K=0,\\
   \sinh(\sqrt{-K}r)/\sqrt{-K},& K<0 ,
 \end{cases}\\
 f_K(r)&=\left(n\int_0^r\operatorname{sn}_K(s)^{n-1}\,\dd s\right)^{1/n},
 & f_K(r)^{n-1}f_K'(r)&=\operatorname{sn}_K(r)^{n-1}.
\end{align*}
Hence the radial map \((r,\theta)\mapsto f_K(r)\theta\) preserves volume.
In normal coordinates it is smooth at the origin since
\(f_K(r)/r\) is a positive smooth even function there.
For \(r>0\) its radial and angular length factors are
\(f_K'(r)=(\operatorname{sn}_K(r)/f_K(r))^{n-1}\) and
\(f_K(r)/\operatorname{sn}_K(r)\). For \(r\le2R\), Taylor's formula gives
\[
 \frac{\operatorname{sn}_K(r)}r=1+O(|K|r^2),\qquad
 f_K(r)^n=r^n\big(1+O_n(|K|r^2)\big).
\]
The two length factors and their reciprocals are bounded by
\(1+C_n|K|R^2\) on the \(2R\)-ball. Let \(F_j\) be the radial map
on \(B_{3R}(p_j)\) followed by a translation. Choose the images of
these balls to have pairwise disjoint closures and to form a locally finite
family. The finite chambers of \(Q_j\) are contained in
\(\overline B_{r_j}(p_j)\) with \(r_j<2R\), so all their interfaces lie in
the region of the distortion estimate. Define
\[
 \widehat Q_i=\bigcup_j F_j((Q_j)_i)\quad(1\le i\le k),\qquad
 \widehat Q_{k+1}=\R^n\setminus\bigcup_{i=1}^k\widehat Q_i.
\]
The area formula \eqref{eq:area-flow} gives
\[
 |\widehat Q_i|_{\R^n}=\sum_j |(Q_j)_i|_{X_K}=u_i\quad(i\le k),\qquad
 P_{\R^n}(\widehat Q)\le(1+C_n|K|R^2)^m\sum_j P_{X_K}(Q_j).
\]
Use the piece perimeter bound and enlarge \(C_n\). Then
\begin{equation}\label{eq:flat-lower}
 I_0(u)\le (1+C_n|K|R^2)\big(P_{X_K}(\Omega)+C_n W/R\big).
\end{equation}
Take the infimum over \(\Omega\) and use \(R_j=|K_j|^{-1/3}\) for
\(K_j\ne0\). Since
\(|K_j|R_j^2\to0\) and \((\sum_i u_i^{(j)})/R_j\to0\), continuity of \(I_0\)
gives \(\liminf_j I_{K_j}(u^{(j)})\ge I_0(u)\).
Terms with \(K_j=0\) are covered by the same continuity.

\Step{The upper limit.}
Set
\[
 \alpha_j=\min\{1,\min_i(u_i^{(j)}/u_i)^{1/n}\}\longrightarrow1,\qquad
 d_{ij}=u_i^{(j)}-\alpha_j^nu_i\ge0,\quad d_{ij}\longrightarrow0 .
\]
Shrink a bounded minimizer at \(u\) by \(\alpha_j\) and add a ball
to each finite chamber with volume deficit \(d_{ij}>0\). Choose fixed centers
separated from one another and outside a closed ball centered at the origin
that contains the original finite chambers. As \(d_{ij}\to0\), the added balls have disjoint
closures and lie in the exterior of the scaled cluster for large \(j\).
Write \(\widetilde Q^{(j)}\) for the corrected cluster. Then
\begin{align*}
 |\widetilde Q^{(j)}_i|_{\R^n}&=\alpha_j^n u_i+d_{ij}=u_i^{(j)}
 \quad(i\le k),\\
 P_{\R^n}(\widetilde Q^{(j)})
  &=\alpha_j^m I_0(u)+\gamma_n\sum_i d_{ij}^{m/n}
                         \longrightarrow I_0(u).
\end{align*}
The corrected finite cells lie in a common fixed Euclidean ball
for large \(j\), on which the inverse radial chart \(\Psi_j\) is
defined, preserves volume, and has length distortion \(1+o(1)\).
The chart contains the closures of the finite chambers and hence all
the interfaces. Transport the finite chambers by \(\Psi_j\) and take
their complement as the exterior in \(X_{K_j}\). The area formula gives
\begin{align*}
 \Omega_i^{(j)}&=\Psi_j(\widetilde Q_i^{(j)}),\qquad
       |\Omega_i^{(j)}|_{X_{K_j}}=u_i^{(j)} \quad(1\le i\le k),\\
 \Omega_{k+1}^{(j)}&=X_{K_j}\setminus\bigcup_{i=1}^k\Omega_i^{(j)},\\
 I_{K_j}(u^{(j)})&\le P_{X_{K_j}}(\Omega^{(j)})
       \le(1+o(1))P_{\R^n}(\widetilde Q^{(j)}) .
\end{align*}
Taking the upper limit gives \(\limsup_j I_{K_j}(u^{(j)})\le I_0(u)\).
\end{proof}

\subsection{Pointwise comparison and the lift of a minimizer}

\begin{lemma}[Pointwise lower bound]\label{lem:ray}
Let \(\Omega\) be a spherical cluster as in Proposition~\ref{prop:orbit}.
Its orbit deficit is either identically zero or satisfies, for a
constant \(c>0\) depending on \(\Omega\),
\begin{equation}\label{eq:ray}
 J(r,\theta)\ge c(\sinh r)^{-m}\qquad(r\ge1,\ \theta\in\Sn^n).
\end{equation}
\end{lemma}

\begin{proof}
The spherical theorem gives \(J\ge0\), so \eqref{eq:orbit}
implies \(\Delta J\le0\). If \(J\not\equiv0\), the strong
minimum principle gives \(J>0\). Let \(b_n\) be as in
Lemma~\ref{lem:radial}. Set \(c=\min_{\theta\in\Sn^n}J(1,\theta)/b_n(1)>0\)
and \(f=(J-cb_n)/h_n\) on \(r\ge1\).
By \eqref{eq:ground-state} and the equation for \(b_n\),
\[
 \diver(h_n^2\nabla f)=h_n(\Delta+m)(J-cb_n)\le0 .
\]
Since \(h_n^2>0\) on the compact annulus \(1\le r\le R\), the
minimum principle and the bounds at its two boundaries give
\[
 f(r,\theta)\ge\min\left\{\min_{\eta\in\Sn^n}f(1,\eta),\
                          \min_{\eta\in\Sn^n}f(R,\eta)\right\}
           \ge -c\,\frac{b_n(R)}{h_n(R)} .
\]
Let \(R\to\infty\) at a fixed comparison point. By
Lemma~\ref{lem:radial}, \(b_n(R)/h_n(R)\to0\), so \(f\ge0\).
\end{proof}

\begin{proposition}[Rigidity of Euclidean minimizers]\label{prop:eu-rigidity}
Let \(n\ge2\), \(2\le q\le n+2\), and \(u\in(0,\infty)^{q-1}\).
Every Euclidean perimeter minimizer at finite cell volumes \(u\)
is standard. In particular a standard Euclidean cluster exists at \(u\)
and has perimeter \(I_0(u)\).
\end{proposition}

\begin{proof}
\Step{The rescaled lift.}
Let \(F\) be a Euclidean minimizer and take bounded representatives
of its finite cells as in Lemma~\ref{lem:flat}. Identify the
Euclidean space with \(p^\perp\) for a fixed \(p\in\Sn^n\), and lift
by \eqref{eq:stereo-scale} to a spherical cluster \(A\). The lift
of the finite regions is supported away from \(p\), so
\eqref{eq:area-flow} applies in a chart containing their closures.
The lifted cluster has finite perimeter and its exterior contains
a neighborhood of \(p\). In the Euclidean coordinate \(z\),
\(p\cdot x(z)=(|z|^2-1)/(1+|z|^2)\). On the ray \(y=(\sinh r\,p,\cosh r)\) set \(t=e^{-r}\). Then
\begin{align*}
 u_x(y)&=\cosh r-\sinh r\,p\cdot x=\frac{1+t^2|z|^2}{t(1+|z|^2)},\\
 \lambda_y(x)&=\frac{t(1+|z|^2)}{1+t^2|z|^2}.
\end{align*}
For \(g_yZ(x)\), let \(a_x\) denote its spatial component along \(p\).
The component in \(p^\perp\) is unchanged, so
\[
 a_x=\cosh r\,p\cdot x-\sinh r,\qquad
 u_x(y)-a_x=t^{-1}(1-p\cdot x),\qquad
 \pi_p(\varphi_{g_y}(x))=\frac{\operatorname{proj}_{p^\perp}x}{u_x(y)-a_x}=tz .
\]
The transformed cluster is \(A_t=\varphi_{g_y}(A)\). The
combined length factor from \(F\) to \(A_t\) is
\(t\ell_p(x(tz))=2t/(1+t^2|z|^2)\).
Put \(w(t)=(w_i(t))_{i<q}\), the vector of finite-label
volumes after scaling the length by \((2t)^{-1}\).
By \eqref{eq:area-flow} and dominated convergence,
\begin{align*}
 w_i(t):=\frac{V_i(A_t)}{(2t)^n}
   &=\int_{F_i}(1+t^2|z|^2)^{-n}\,\dd z\longrightarrow u_i
            &&(i<q),\\
 \frac{P_{\Sn^n}(A_t)}{(2t)^m}
   &=\sum_{i<j}\int_{\Sigma_{ij}(F)}(1+t^2|z|^2)^{-m}\,\dd\HH^m
     \longrightarrow I_0(u).
\end{align*}
A length rescaling by \((2t)^{-1}\) turns the sphere into \(X_{4t^2}\).
The finite cell volumes become \(w(t)\), and the remaining label
has the complementary volume. By the spherical theorem and
Lemma~\ref{lem:flat},
\[
 \frac{P_s(V(A_t))}{(2t)^m}=I_{4t^2}(w(t))\longrightarrow I_0(u).
\]
\Step{Vanishing of the deficit.}
Subtracting the two perimeter limits gives \(J(r,p)=o(t^m)\).
Since \((\sinh r)^{-m}\sim 2^m t^m\), Lemma~\ref{lem:ray}
forces \(J\equiv0\). The spherical equality classification
then gives a standard cluster \(A\) up to isometry and null sets.
\Step{The projection pole.}
The standard representative has \(p\) in its open exterior cell.
Indeed, a neighborhood of \(p\) is exterior almost everywhere.
Thus \(p\) lies in the closure of the standard exterior. If it
were on its boundary,
pull back to \(S_0\) and choose a finite label \(i\) tied for the minimum
there. At the pulled-back point \(x\), choose \(a\) with \(C_0a=-\Pi_E e_i\).
The centered simplex gives \(\operatorname{im}C_0=E\), so such an \(a\) exists and
\[
 (c_i^0-c_j^0)\cdot\frac{x+sa}{|x+sa|}
 =\frac{(c_i^0-c_j^0)\cdot x-s}{|x+sa|}<0
 \qquad(j\ne i,\ 0<s\ll1).
\]
The open finite cell would occupy positive volume in every
neighborhood of \(p\), contradicting the exterior neighborhood of
the lift. Projection from the interior of this exterior cell gives a standard
\(F\) by \eqref{eq:stereo-scale} and Definition~\ref{def:standard}.
Existence of the Euclidean minimizer gives the last assertion.
\end{proof}

For \(k=q-1\), the standard family in Definition~\ref{def:standard}
is the simplex projection family of \cite[\S2]{Montesinos}.
Montesinos Amilibia \cite[Theorem~4.2]{Montesinos} proves that
for \(n\ge2\), \(1\le k\le n+1\), and each prescribed ordered
\(k\)-tuple of positive finite volumes, the standard \(k\)-bubble
in \(\R^n\) is unique up to label-preserving Euclidean isometry.
Proposition~\ref{prop:eu-rigidity} shows that every minimizer is in
this family. Conversely, any cluster isometric to that standard
bubble has the same volume vector and perimeter. This completes the
Euclidean part of Theorem~\ref{thm:main}.

\section*{Acknowledgment of AI assistance}
The author used ChatGPT in preparing and revising this manuscript and takes
responsibility for its mathematical content and references.

\phantomsection
\par\medskip
\noindent School of Mathematical Sciences, Fudan University, Shanghai 200433, China\\
\textit{Email}\enspace\href{mailto:wangzh25@m.fudan.edu.cn}{\texttt{wangzh25@m.fudan.edu.cn}}


\addcontentsline{toc}{section}{\refname}
\begingroup
\small
\begin{thebibliography}{99}
\raggedright
\setlength{\itemsep}{2pt plus 1pt minus 1pt}
\bibitem{Allard}
W. K. Allard,
\emph{On the first variation of a varifold},
Ann. of Math. (2) \textbf{95} (1972), no.~3, 417--491.
\href{https://doi.org/10.2307/1970868}{doi:10.2307/1970868}.

\bibitem{Almgren}
F. J. Almgren, Jr.,
\emph{Existence and regularity almost everywhere of solutions to
elliptic variational problems with constraints},
Mem. Amer. Math. Soc. \textbf{4} (1976), no.~165, viii+199 pp.
\href{https://doi.org/10.1090/memo/0165}{doi:10.1090/memo/0165}.

\bibitem{BDF}
V. B\"ogelein, F. Duzaar, and N. Fusco,
\emph{A quantitative isoperimetric inequality on the sphere},
Adv. Calc. Var. \textbf{10} (2017), no.~3, 223--265.
\href{https://doi.org/10.1515/acv-2015-0042}{doi:10.1515/acv-2015-0042}.

\bibitem{Corneli}
J. Corneli, N. Hoffman, P. Holt, G. Lee, N. Leger, S. Moseley,
and E. Schoenfeld,
\emph{Double bubbles in \(\Sn^3\) and \(\Hy^3\)},
J. Geom. Anal. \textbf{17} (2007), no.~2, 189--212.
\href{https://doi.org/10.1007/BF02930720}{doi:10.1007/BF02930720}.
\href{https://arxiv.org/abs/0811.3413v2}{arXiv:0811.3413v2}.

\bibitem{CottonFreeman}
A. Cotton and D. Freeman,
\emph{The double bubble problem in spherical space and hyperbolic space},
Int. J. Math. Math. Sci. \textbf{32} (2002), no.~11, 641--699.
\href{https://doi.org/10.1155/S0161171202207188}{doi:10.1155/S0161171202207188}.

\bibitem{CoxTriple}
C. Cox, L. Harrison, M. Hutchings, S. Kim, J. Light, A. Mauer,
and M. Tilton,
\emph{The shortest enclosure of three connected areas in \(\R^2\)},
Real Anal. Exchange \textbf{20} (1994/95), no.~1, 313--335.

\bibitem{Foisy}
J. Foisy, M. Alfaro Garcia, J. F. Brock, N. Hodges, and J. Zimba,
\emph{The standard double soap bubble in \(\R^2\) uniquely minimizes perimeter},
Pacific J. Math. \textbf{159} (1993), no.~1, 47--59.
\href{https://doi.org/10.2140/pjm.1993.159.47}{doi:10.2140/pjm.1993.159.47}.

\bibitem{HalesSphere}
T. C. Hales,
\emph{The honeycomb problem on the sphere},
Preprint, \href{https://arxiv.org/abs/math/0211234}{arXiv:math/0211234}, 2002.

\bibitem{HassSchlafly}
J. Hass and R. Schlafly,
\emph{Double bubbles minimize},
Ann. of Math. (2) \textbf{151} (2000), no.~2, 459--515.
\href{https://doi.org/10.2307/121042}{doi:10.2307/121042}.

\bibitem{Hatcher}
A. Hatcher,
\emph{Algebraic Topology},
Cambridge University Press, Cambridge, 2002.

\bibitem{Hutchings}
M. Hutchings,
\emph{The structure of area-minimizing double bubbles},
J. Geom. Anal. \textbf{7} (1997), no.~2, 285--304.
\href{https://doi.org/10.1007/BF02921724}{doi:10.1007/BF02921724}.

\bibitem{HMRR}
M. Hutchings, F. Morgan, M. Ritor\'e, and A. Ros,
\emph{Proof of the double bubble conjecture},
Ann. of Math. (2) \textbf{155} (2002), no.~2, 459--489.
\href{https://doi.org/10.2307/3062123}{doi:10.2307/3062123}.

\bibitem{KMT}
J. Kitagawa, Q. M\'erigot, and B. Thibert,
\emph{Convergence of a Newton algorithm for semi-discrete optimal transport},
J. Eur. Math. Soc. (JEMS) \textbf{21} (2019), no.~9, 2603--2651.
\href{https://doi.org/10.4171/JEMS/889}{doi:10.4171/JEMS/889}.

\bibitem{LawlorWeighted}
G. R. Lawlor,
\emph{Double bubbles for immiscible fluids in \(\R^n\)},
J. Geom. Anal. \textbf{24} (2014), no.~1, 190--204.
\href{https://doi.org/10.1007/s12220-012-9333-1}{doi:10.1007/s12220-012-9333-1}.

\bibitem{Lawlor}
G. R. Lawlor,
\emph{Perimeter-minimizing triple bubbles in the plane and the
2-sphere},
Anal. Geom. Metr. Spaces \textbf{7} (2019), no.~1, 45--61.
\href{https://doi.org/10.1515/agms-2019-0004}{doi:10.1515/agms-2019-0004}.

\bibitem{Maggi}
F. Maggi,
\emph{Sets of Finite Perimeter and Geometric Variational Problems:
An Introduction to Geometric Measure Theory},
Cambridge Stud. Adv. Math. 135, Cambridge University Press,
Cambridge, 2012.
\href{https://doi.org/10.1017/CBO9781139108133}{doi:10.1017/CBO9781139108133}.

\bibitem{Masters}
J. D. Masters,
\emph{The perimeter-minimizing enclosure of two areas in \(\Sn^2\)},
Real Anal. Exchange \textbf{22} (1996/97), no.~2, 645--654.

\bibitem{McCann}
R. J. McCann,
\emph{A convexity principle for interacting gases},
Adv. Math. \textbf{128} (1997), no.~1, 153--179.
\href{https://doi.org/10.1006/aima.1997.1634}{doi:10.1006/aima.1997.1634}.

\bibitem{MilmanICM}
E. Milman,
\emph{Multi-bubble isoperimetric problems},
in \emph{Proceedings of the International Congress of Mathematicians 2026},
Vol.~4, S. Friedlander and Y. Tschinkel (eds.), SIAM, Philadelphia, 2026,
678--697.
\href{https://doi.org/10.1137/25M1804224}{doi:10.1137/25M1804224}.

\bibitem{MNgaussian}
E. Milman and J. Neeman,
\emph{The Gaussian double-bubble and multi-bubble conjectures},
Ann. of Math. (2) \textbf{195} (2022), no.~1, 89--206.
\href{https://doi.org/10.4007/annals.2022.195.1.2}{doi:10.4007/annals.2022.195.1.2}.

\bibitem{MNstructure}
E. Milman and J. Neeman,
\emph{The structure of isoperimetric bubbles on \(\R^n\) and \(\Sn^n\)},
Acta Math. \textbf{234} (2025), no.~1, 71--188.
\href{https://doi.org/10.4310/ACTA.2025.v234.n1.a2}{doi:10.4310/ACTA.2025.v234.n1.a2}.
\href{https://arxiv.org/abs/2205.09102v4}{arXiv:2205.09102v4}.

\bibitem{MNplateau}
E. Milman and J. Neeman,
\emph{Plateau bubbles and the quintuple bubble theorem on \(\Sn^n\)},
Preprint, \href{https://arxiv.org/abs/2307.08164v3}{arXiv:2307.08164v3}, 2024.

\bibitem{MNboundary}
E. Milman and J. Neeman,
\emph{On the connectedness of a minimizing cluster's boundary},
Preprint, \href{https://arxiv.org/abs/2512.15403v2}{arXiv:2512.15403v2}, 2026.

\bibitem{MilmanXu}
E. Milman and B. Xu,
\emph{Standard bubbles (and other M\"obius-flat partitions) on model spaces are stable},
Preprint, \href{https://arxiv.org/abs/2504.11185v1}{arXiv:2504.11185v1}, 2025.

\bibitem{Montesinos}
A. Montesinos Amilibia,
\emph{Existence and uniqueness of standard bubble clusters of given
volumes in \(\R^N\)},
Asian J. Math. \textbf{5} (2001), no.~1, 25--31.
\href{https://doi.org/10.4310/AJM.2001.v5.n1.a3}{doi:10.4310/AJM.2001.v5.n1.a3}.

\bibitem{MorganSoap}
F. Morgan,
\emph{Soap bubbles in \(\R^2\) and in surfaces},
Pacific J. Math. \textbf{165} (1994), no.~2, 347--361.
\href{https://doi.org/10.2140/pjm.1994.165.347}{doi:10.2140/pjm.1994.165.347}.

\bibitem{NPST}
M. Novaga, E. Paolini, E. Stepanov, and V. M. Tortorelli,
\emph{Isoperimetric clusters in homogeneous spaces via concentration compactness},
J. Geom. Anal. \textbf{32} (2022), no.~11, Article~263.
\href{https://doi.org/10.1007/s12220-022-01009-8}{doi:10.1007/s12220-022-01009-8}.

\bibitem{PaoliniTam}
E. Paolini and A. Tamagnini,
\emph{Minimal clusters of four planar regions with the same area},
ESAIM Control Optim. Calc. Var. \textbf{24} (2018), no.~3, 1303--1331.
\href{https://doi.org/10.1051/cocv/2017066}{doi:10.1051/cocv/2017066}.

\bibitem{PaoliniTor}
E. Paolini and V. M. Tortorelli,
\emph{The quadruple planar bubble enclosing equal areas is symmetric},
Calc. Var. Partial Differential Equations \textbf{59} (2020),
no.~1, Article~20.
\href{https://doi.org/10.1007/s00526-019-1687-9}{doi:10.1007/s00526-019-1687-9}.

\bibitem{RHLS}
B. W. Reichardt, C. Heilmann, Y. Y. Lai, and A. Spielman,
\emph{Proof of the double bubble conjecture in \(\R^4\) and certain higher dimensional cases},
Pacific J. Math. \textbf{208} (2003), no.~2, 347--366.
\href{https://doi.org/10.2140/pjm.2003.208.347}{doi:10.2140/pjm.2003.208.347}.

\bibitem{Reichardt}
B. W. Reichardt,
\emph{Proof of the double bubble conjecture in \(\R^n\)},
J. Geom. Anal. \textbf{18} (2008), no.~1, 172--191.
\href{https://doi.org/10.1007/s12220-007-9002-y}{doi:10.1007/s12220-007-9002-y}.

\bibitem{Schechtman}
G. Schechtman,
\emph{Approximate Gaussian isoperimetry for \(k\) sets},
in \emph{Geometric Aspects of Functional Analysis},
B. Klartag, S. Mendelson, and V. D. Milman (eds.),
Lecture Notes in Math. 2050, Springer, Berlin, Heidelberg, 2012, 373--379.
\href{https://doi.org/10.1007/978-3-642-29849-3_23}{doi:10.1007/978-3-642-29849-3\_23}.

\bibitem{SullivanMorgan}
J. M. Sullivan and F. Morgan (eds.),
\emph{Open problems in soap bubble geometry},
Internat. J. Math. \textbf{7} (1996), no.~6, 833--842.
\href{https://doi.org/10.1142/S0129167X9600044X}{doi:10.1142/S0129167X9600044X}.

\bibitem{Taylor}
J. E. Taylor,
\emph{The structure of singularities in soap-bubble-like and soap-film-like minimal surfaces},
Ann. of Math. (2) \textbf{103} (1976), no.~3, 489--539.
\href{https://doi.org/10.2307/1970949}{doi:10.2307/1970949}.

\bibitem{Wang}
Z. Wang,
\emph{Noncritical multi-bubbles and hyperbolic double bubbles},
Preprint, \href{https://arxiv.org/abs/2611.00252v1}{arXiv:2611.00252v1}, 2026.

\bibitem{WangHtwo}
Z. Wang,
\emph{Triple bubbles in the hyperbolic plane},
Preprint, \href{https://arxiv.org/abs/2611.01367v1}{arXiv:2611.01367v1}, 2026.

\bibitem{Wichiramala}
W. Wichiramala, \emph{Proof of the planar triple bubble conjecture},
J. Reine Angew. Math. \textbf{567} (2004), 1--49.
\href{https://doi.org/10.1515/crll.2004.011}{doi:10.1515/crll.2004.011}.
\end{thebibliography}
\endgroup
\end{document}